\documentclass[11pt,a4paper]{article}
\usepackage{amsmath, amsfonts, amssymb,amsthm}
\usepackage{parskip}
\usepackage{enumitem}
\usepackage{xcolor}
\usepackage{mathrsfs}
\usepackage{cite}
\usepackage{hyperref}
\usepackage{latexsym}
\usepackage{comment}
\usepackage{graphicx}
\usepackage{subcaption}
\usepackage{float}

\usepackage[left=1in, right=1in,top=1in,bottom=1in]{geometry}
\allowdisplaybreaks

\newcommand{\be} {
\begin{equation}
}
\newcommand{\ee} {
\end{equation}
}
\newcommand{\bea} {\begin{eqnarray}}
\newcommand{\eea} {\end{eqnarray}}
\newcommand{\Bea} {\begin{eqnarray*}}
\newcommand{\Eea} {\end{eqnarray*}}
\newcommand{\noi} {\noindent}

\newcommand{\de} {\delta}
\newcommand{\ga} {\gamma}

\newcommand{\la} {\lambda}

\def\dx{\,{\rm d}x}

\def\R{{\mathbb R}}

\def\C{{C_{a,b,q}}}
\newcommand{\ra} {\rightarrow}

\providecommand{\ra}{\rightarrow}
\providecommand{\ep}{\varepsilon}

\newcommand{\vr}{\varrho}
\newcommand{\dmu}{\,d\mu}

\newcommand{\dtau}{\,d\tau}

\newcommand{\Hsp}{\mathcal{H}}
\newcommand{\qflat}{q_c}

\newcommand{\norm}[1]{\left\|#1\right\|}
\newcommand{\abs}[1]{\left|#1\right|}
\newcommand{\Da}[1]{\big\|\abs{x}^{-a}\nabla #1\big\|_{2}}

\providecommand{\ra}{\rightarrow}

\hypersetup{
colorlinks=true,
linkcolor=red,
filecolor=blue,
urlcolor=blue,
citecolor=black,
}
\numberwithin{equation}{section}

\newtheorem{theorem}{Theorem}[section]
\theoremstyle{definition}
\newtheorem{definition}[theorem]{Definition}
\theoremstyle{remark}
\newtheorem{rem}[theorem]{Remark}
\theoremstyle{plain}
\newtheorem{lemma}[theorem]{Lemma}
\newtheorem{prop}[theorem]{Proposition}

\newtheorem{co}[theorem]{Corollary}
\numberwithin{equation}{section}

\begin{document}
\date{}
\title{
Normalized ground states of a Schr\"odinger equation with Caffarelli–Kohn–Nirenberg weights: well-posedness, uniqueness and stability
}
     \author{ {\bf Asmita Rai$\,$\footnote{e-mail: {\tt asmita.rai65@gmail.com}}, Divya Goel$\,$\footnote{e-mail: {\tt divya.mat@iitbhu.ac.in}}} \\ Department of Mathematical Sciences, Indian Institute of Technology (BHU),\\ Varanasi 221005, India.}

\maketitle

\begin{abstract}

We study the Cauchy problem for the nonlinear Schr\"odinger equation
$$
i\partial_t u+\operatorname{div}\big(|x|^{-2a}\nabla u\big)+\beta|x|^{-bq}|u|^{q-2}u=0\quad\text{in }\mathbb{R}^N,\qquad u(0)=u_0,
$$
whose diffusion and nonlinearity both  have Caffarelli--Kohn--Nirenberg weights. In the mass-subcritical regime, we prove that this problem is globally well-posed in the energy space, without symmetry assumptions. We also prove that the energy has a minimizer on each mass sphere, that this minimizer is unique up to a constant phase, and that its orbit is stable. Below the critical exponent of the Caffarelli--Kohn--Nirenberg inequality, the positive radial solution is unique and gives the best constant in this inequality. At and above the mass-critical exponent, this solution gives conditions for global existence. The proofs combine an abstract energy method with Strichartz estimates for a Bessel operator in the dimension $N/(a+1)$, which is in general not an integer, and for an inverse-square potential on a metric cone.


\end{abstract}

\section{Introduction}

In this paper, we study the Cauchy problem for the inhomogeneous nonlinear Schr\"odinger equation with a singular weighted diffusion,
\begin{equation}\label{e1}
\begin{cases}
i\partial_t u +L_a u+ \beta \dfrac{|u|^{q-2}u}{|x|^{bq}}=0, \quad (t,x) \in \R \times \R^N, \\[2mm] u(0,x) = u_0(x),
\end{cases}
\end{equation}
where $N\ge3$, $u:\R\times\R^N\to\mathbb C$, $\beta>0$, the operator is
\begin{align*}
L_a u:=\operatorname{div}\big(|x|^{-2a}\nabla u\big),
\end{align*}
and the parameters satisfy
\begin{equation}\label{eq:hyp}
0<a<\frac{N-2}{2},\qquad a<b<a+1,\qquad
2<q<\qflat,
\end{equation}
with
\begin{align*}
\qflat=2+\frac{4(1+a-b)}{N+2b}.
\end{align*}
Equations of the form \eqref{e1} arise in nonlinear optics and in the theory of Bose--Einstein condensates, when the medium is not homogeneous. The nonlinearity $|x|^{-bq}|u|^{q-2}u$ models the propagation of a laser beam in a plasma whose electron density varies in space, see Gill~\cite{gill2000optical} and Liu and Tripathi~\cite{liu1994laser}. It also models a condensate whose scattering length is modulated in space~\cite{belmonte2007lie}. These references concern only the inhomogeneous nonlinearity, and our motivation for the weight $|x|^{-2a}$ in the diffusion is mathematical. The operator $L_a$ is associated with the Caffarelli--Kohn--Nirenberg (CKN) inequality~\cite{caffarelli1984first}, and \eqref{e1} is the Schr\"odinger flow whose energy this inequality controls. For $a=0$, \eqref{e1} is the inhomogeneous nonlinear Schr\"odinger equation (INLS), see~\cite{genoud2008schrodinger,farah2016global,guzman2017well}. For a variable coefficient in the mass-critical case, see~\cite{merle1996nonexistence}.

Solutions of \eqref{e1} conserve the mass $\norm{u(t)}_2^2$ and the energy $\mathcal E(u(t))$, where $\mathcal E$ is defined in \eqref{eq:energy} below and $\norm\cdot_p$ denotes the norm of $L^p(\R^N)$. The mass is the number of particles of a condensate and the power of a beam, so it is natural to prescribe it.

A standing wave is a solution of the form $u(t,x)=e^{i\lambda t}v(x)$ with $\lambda\in\R$. It solves \eqref{e1} if and only if $v$ solves
\begin{equation}\label{main2}
-L_a v+\lambda v-\beta\frac{|v|^{q-2}v}{|x|^{bq}}=0\qquad\text{in}~\R^N.
\end{equation}
One may fix $\lambda$ and study \eqref{main2} as an elliptic equation. This is done in~\cite{iyer2025solitary} for the related degenerate operator $\operatorname{div}(|x|^{2a}\nabla\,\cdot)$. It is also done in~\cite{catrina2001caffarelli} for $\lambda=0$, where \eqref{main2} is the Euler equation of the CKN inequality. We prescribe the mass instead. Then $\lambda$ is unknown and appears as a Lagrange multiplier. The solutions are called normalized solutions.

We work in the weighted Sobolev space
\begin{align*}
\mathcal H=\Big\{v\in L^2(\R^N):\ |x|^{-a}\nabla v\in L^2(\R^N)\Big\},\qquad \norm v_{\mathcal H}^2=\norm{\,|x|^{-a}\nabla v\,}_{2}^2+\norm v_{2}^2,
\end{align*}
and in its subspace $\mathcal H_r$ of radially symmetric functions. The energy functional associated with \eqref{main2} is
\begin{equation}\label{eq:energy}
\mathcal{E}(v) = \frac{1}{2}\int_{\R^N} |x|^{-2a}|\nabla v|^2 \, dx - \frac{\beta}{q}\int_{\R^N} |x|^{-bq}|v|^q \, dx,
\end{equation}
and for $\vr>0$ the constraint set is the mass sphere
\begin{align*}
S_\vr=\Big\{v\in\mathcal H:\ \norm v_{2}^2=\vr^2\Big\}.
\end{align*}
We consider the minimization problem
\begin{equation}\label{eq:min_prob}
m(\vr) := \inf_{v \in S_\vr}  \mathcal{E}(v), \qquad \mathcal{M}_\vr := \{v \in S_\vr :  \mathcal{E}(v) = m(\vr)\}.
\end{equation}
\begin{definition}\label{def:groundstate}
A function $v\in S_\vr$ is called a normalized ground state of \eqref{main2} with mass $\vr^2$ if $\mathcal E(v)=m(\vr)$, that is, if $v\in\mathcal M_\vr$. Every such $v$ solves \eqref{main2} for some $\lambda\in\R$, which is the Lagrange multiplier associated with the constraint (see Lemma~\ref{lemz16}).
\end{definition}
We do not restrict $S_\vr$ to radial functions. By Theorem~\ref{thm:main}\textit{(i)} below, every normalized ground state is, up to a constant phase, positive and radial.

The energy is controlled by the CKN inequality.
\begin{prop}[Caffarelli--Kohn--Nirenberg~\cite{caffarelli1984first}]\label{propz1}
Let $N\ge3$, $0<a<\frac{N-2}{2}$, $a<b<a+1$ and $2\le q\le 2^{\sharp}$, where
\begin{align*}
2^{\sharp}:=\frac{2N}{N-2(a+1-b)}
\end{align*}
is the CKN-critical exponent. Then there exists $\C=\C(N,a,b,q)>0$ such that
\begin{equation}\label{c1}
\||x|^{-b}v\|_q^q \leq \C \||x|^{-a}\nabla v\|^{\delta_qq}_2 ~\|v\|_2^{(1-\delta_q)q},
\qquad v\in\mathcal H,
\tag{CKN}
\end{equation}
where
\begin{align*}
{\delta_q}=\frac{(N+2b)q-2N}{2q(1+a)}\in(0,1].
\end{align*}
From now on, $\C$ denotes the best constant in \eqref{c1}.
\end{prop}
In~\cite{caffarelli1984first} the inequality is stated for $C_c^\infty(\R^N)$. It extends to $\mathcal H$, because $C_c^\infty(\R^N)$ is dense in $\mathcal H$. Indeed, since $a<\frac N2$, the weight $|x|^{-2a}$ belongs to the Muckenhoupt class $A_2$. So mollification converges in $\mathcal H$, and a cut-off at infinity completes the approximation. A cut-off near the origin shows that $C_c^\infty(\R^N\setminus\{0\})$ is also dense in $\mathcal H$, because $N-2-2a>0$.

The mass-critical exponent $\qflat$ is the value of $q$ at which $\delta_qq=2$. It satisfies $\qflat<2^\sharp$, because $2N(N+2b)-(2N+4+4a)(N+2b-2-2a)=8(1+a)(1+a-b)>0$. For $2<q<\qflat$ the energy is bounded from below on $S_\vr$. For $q>\qflat$ the infimum in \eqref{eq:min_prob} is $-\infty$. For $q=\qflat$ the two terms of $\mathcal E$ scale in the same way under $v\mapsto v_t$. Then $m(\vr)$ is $0$ or $-\infty$ according as $\vr\le\norm Q_2$ or $\vr>\norm Q_2$, where $Q$ is the ground state of Theorem~\ref{thm:wide} (Remark~\ref{remz5}). We therefore assume $q<\qflat$ in \eqref{eq:hyp}.

We use $a>0$ in Lemmas~\ref{lemz15} and~\ref{lemz27}, where we need $a(N-2-a)>0$ and a cone whose cross-section is a sphere of radius $a+1>1$. We use $b>a$ in Lemma~\ref{lemz15}, where the weight $|x|^{-(b-a)q}$ must be decreasing, and in Lemma~\ref{lemz12}, where we need $2^\sharp<\frac{2N}{N-2}$. Hypothesis \eqref{eq:hyp} excludes the degenerate case $-1<a<0$, $b=0$, studied in~\cite{iyer2025solitary,gou2026radial}.

For $q<\qflat$ we study the stability of the set $\mathcal M_\vr$ of minimizers in \eqref{eq:min_prob}, in the following sense.

\begin{definition}\label{d10}
The set $\mathcal M_\vr$ is orbitally stable in $\Hsp$ if for every $\ep>0$ there is $\delta>0$ such that, for every $u_0\in\Hsp$ with
\begin{align*}
\inf_{v\in\mathcal M_\vr}\norm{u_0-v}_{\Hsp}<\delta,
\end{align*}
the solution $u$ of \eqref{e1} with $u(0)=u_0$ is global and satisfies
\begin{align*}
\sup_{t\in\R}\ \inf_{v\in\mathcal M_\vr}\norm{u(t)-v}_{\Hsp}<\ep .
\end{align*}
\end{definition}

We now review the results on normalized solutions and their stability, on the Cauchy problem for \eqref{e1}, and on the uniqueness of ground states. For stability, we follow Cazenave and Lions~\cite{cazenave1982orbital}. If every minimizing sequence of the energy on the mass sphere is relatively compact, then the set of minimizers is orbitally stable. This variational approach needs no information on the spectrum of the linearized operator. Such information is the basis of the theory of Grillakis, Shatah and Strauss~\cite{grillakis1987stability}. The approach works below the mass-critical threshold of Weinstein~\cite{weinstein1983nonlinear}. Above it, the energy is not bounded from below on the mass sphere. Normalized solutions are then found on the Pohozaev manifold~\cite{jeanjean1997existence,soave2020normalized1}. Soave~\cite{soave2020normalized} and Wei and Wu~\cite{wei2022normalized} treated the Sobolev critical case, and Jeanjean, Jendrej, Le and Visciglia~\cite{jeanjean2022orbital} proved the orbital stability of its ground states. Closer to our setting, normalized solutions were obtained for the INLS with critical Hardy--Sobolev type nonlinearities~\cite{cardoso2024normalized}. In our previous work~\cite{goel2026normalized}, we studied normalized solutions for the operator $L_a$ with a CKN-critical nonlinearity. There the constraint is the weighted mass $\int_{\R^N}|x|^{-2a}|u|^2\,dx$, and we treated only the elliptic problem. The weighted mass is not conserved by \eqref{e1}. In the present paper, we prescribe the usual mass $\norm u_2^2$, which \eqref{e1} conserves, and we also study the evolution problem.

We turn to the Cauchy problem in the energy space, on which the stability argument relies. For the Laplacian, this theory goes back to Kato~\cite{kato1987nonlinear}, see also  Cazenave~\cite{cazenave2003semilinear} and, for the conservation laws, Ozawa~\cite{ozawa2006remarks}. For the INLS ($a=0$), Genoud and Stuart~\cite{genoud2008schrodinger} used the abstract $H^1$ theory of~\cite{cazenave2003semilinear} to prove orbital stability of standing waves below the mass-critical exponent and instability above it. Guzm\'an~\cite{guzman2017well} and Farah~\cite{farah2016global} obtained local well-posedness in the energy space and the dichotomy between global existence and blow-up, and Genoud~\cite{genoud2012inhomogeneous} obtained the sharp condition for global existence in the mass-critical case. Ramadan and Stefanov~\cite{ramadan2020existence} obtained the existence and stability of solitary waves for an inhomogeneous NLS with sub-Laplacian dispersion. For blow-up and strong instability we refer to~\cite{ardila2021blow}.

Much less is known for $a>0$. Zheng, Ozawa and Zhai~\cite{zheng2023blow} and Zheng and Zhu~\cite{zheng2024strong} proved blow-up and strong instability for \eqref{e1} in the intercritical range, assuming that the Cauchy problem is locally well posed in the energy space. Zheng and Zhu~\cite{zheng2024strong} pointed out that this was an open problem. Under the same assumption, Zheng and Ozawa~\cite{zheng2024blowup} obtained an upper bound for the blow-up rate of radial solutions, and finite-time blow-up without radial symmetry. Our local theory provides this well-posedness for $a<b<a+1$, and Remark~\ref{remz2} explains what it does not cover.

For $a>0$ the difficulty is that no $L^p$ theory is available for $L_a$ on the energy space, as we explain below.  Zhai and Zheng~\cite{zhai2017local} and Zheng~\cite{zheng2019well} studied radial Schr\"odinger equations with operators $r^{p_0}\big(\partial_{rr}+\frac{p_1}{r}\partial_r-\frac{p_2}{r^2}\big)$, which include $L_a$ on radial functions. They obtained Strichartz estimates through a modified Hankel transform, with no boundary condition at the origin. Their well-posedness results do not cover \eqref{e1}. In \cite[Theorem~2.5]{zhai2017local} the weight of the nonlinearity vanishes at the origin. In \cite[Theorem~1.2]{zheng2019well} the nonlinearity is unweighted when the operator is $L_a$, and the weighted data of \cite[Theorem~1.4]{zheng2019well} require $a=N-1$. Neither work gives a Cauchy theory in the energy space or conservation laws.

We now turn to the ground states themselves.  Their energy is controlled by the inequality \eqref{c1}~\cite{caffarelli1984first}. For the critical CKN inequality, without the factor $\norm v_2$, Catrina and Wang~\cite{catrina2001caffarelli} and Wang and Willem~\cite{wang2000singular} studied the existence of extremals.  For $a<0$ the extremals need not be radial. Symmetry breaking was found by Catrina and Wang~\cite{catrina2001caffarelli} and by Felli and Schneider~\cite{felli2003perturbation}. The optimal symmetry range was determined by Dolbeault, Esteban and Loss~\cite{dolbeault2016rigidity}. For $a\ge0$ the extremals are radial~\cite{bouchez2009extremal}. Uniqueness is a separate question. For the Laplacian, the uniqueness of positive radial ground states goes back to Kwong~\cite{kwong1989uniqueness}. For equations with variable coefficients and radial weights, we refer to~\cite{yanagida1991uniqueness,shioji2013generalized,shioji2016uniqueness,fukaya2021uniqueness}. For the degenerate operator $\operatorname{div}(|x|^{2a}\nabla\,\cdot)$ with an unweighted nonlinearity, the radial symmetry, uniqueness, and nondegeneracy of the solitary waves of~\cite{iyer2025solitary} were proved in~\cite{gou2026radial}.

There is no result on standing waves of \eqref{e1} with prescribed mass, or on their stability. Our results address both questions in the mass-subcritical range $2<q<\qflat$, in which the energy is bounded from below. Some of them extend to $2<q<2^\sharp$ (Theorem~\ref{thm:wide}).

In this paper, we first prove that \eqref{e1} is globally well posed in the energy space, with unconditional uniqueness and without symmetry assumptions (Theorem~\ref{thm:main}\textit{(ii)}). For $a<b<a+1$, this answers the question raised in~\cite{zheng2024strong}. For this we prove Strichartz estimates for a Bessel operator in the dimension $\frac N{a+1}$, which is in general not an integer, and for an inverse-square potential on a metric cone. The uniqueness of weak solutions follows the argument of Kato~\cite{kato1987nonlinear} (see also~\cite{cazenave2003semilinear}), and with the conservation laws the argument of Cazenave and Lions~\cite{cazenave1982orbital} then gives the orbital stability of $\mathcal M_\vr$.

Next, we prove that every minimizer is radial, up to a constant phase. As in our previous work~\cite[Lemma~A.4]{goel2026normalized}, we symmetrize $|x|^{-a}|v|$ and not $v$, that is, we use
$$
v^\sharp:=|x|^a\big(|x|^{-a}|v|\big)^*.
$$
There the constraint is the weighted mass $\int_{\R^N}|x|^{-2a}|v|^2\,dx=\big\||x|^{-a}|v|\big\|_2^2$, which the Schwarz symmetrization preserves. Here the constraint is the usual mass
$$
\norm v_2^2=\int_{\R^N}|x|^{2a}\big(|x|^{-a}|v|\big)^2\,dx ,
$$
which it does not preserve. We show in Lemma~\ref{lemz15} that it does not increase, $\norm{v^\sharp}_2\le\norm v_2$, because the weight $|x|^{2a}$ is radially increasing.

We then prove that the positive radial solution is unique (Theorem~\ref{thm:unique}), by the theory of Shioji and Watanabe~\cite[Theorems~1--3]{shioji2016uniqueness}. In the variables $r$ and $\rho$ this approach requires $bq<1+2a$ and $bq<1+a$, and both fail, for instance, for $N=3$, $a=\frac15$, $b=\frac9{10}$ and $q=\frac{11}5$. The variable $\xi=r^k$ of Section~\ref{Sy5} removes both restrictions, so Theorem~\ref{thm:unique} holds in the whole range \eqref{eq:hyp}. Finally, for every $2<q<2^\sharp$ we show that this solution gives the best constant in \eqref{c1} (Theorem~\ref{thm:wide}). Parts \textit{(ii)}--\textit{(iv)} of Theorem~\ref{thm:wide} follow Weinstein~\cite{weinstein1983nonlinear}.

Our first result is the following.
\begin{theorem}\label{thm:main}
Assume \eqref{eq:hyp} and let $\vr>0$. Then:
\begin{itemize}
\item[(i)] \textbf{(Existence and compactness)} $-\infty<m(\vr)<0$, and every minimizing sequence for \eqref{eq:min_prob} is relatively compact in $\mathcal H$. In particular, $\mathcal M_\vr$ is non-empty and compact, and every $v\in\mathcal M_\vr$ is, after multiplication by a constant phase, a positive radial solution of \eqref{main2} with a Lagrange multiplier $\lambda>0$.
\item[(ii)] \textbf{(Global well-posedness)} For every $u_0\in\mathcal H$ the problem \eqref{e1} has a unique global weak solution $u$ with $u(0)=u_0$. Here global means that $u$ is a weak solution in the sense of Definition~\ref{def:weak} on every bounded interval. It is a strong solution, $u\in C(\R;\mathcal H)\cap C^1(\R;\mathcal H^*)$, and
\begin{align*}
\|{u(t)}\|_{2} = \|{u_0}\|_{2}, \quad  \mathcal{E}(u(t)) =  \mathcal{E}(u_0), \quad \forall t \in \R.
\end{align*}
It depends continuously on $u_0$ in $C([-T,T];\mathcal H)$ for every $T>0$, and it is radial if $u_0$ is radial.
\item[(iii)] \textbf{(Orbital stability)} The set $\mathcal M_\vr$ is orbitally stable for \eqref{e1} in $\mathcal H$, in the sense of Definition~\ref{d10}.
\end{itemize}
\end{theorem}

In \textit{(ii)}, the local theory, including the blow-up alternative and the conservation laws, holds for all $2<q<2^{\sharp}$ (Proposition~\ref{propz13}). The restriction $q<\qflat$ is needed to make all solutions global. For $\qflat\le q<2^\sharp$ see Theorem~\ref{thm:wide}. For radial data, the proof of \textit{(ii)} uses only the estimates of~\cite{GAROFALO2027111646} (Propositions~\ref{propz8} and~\ref{propz9}). It gives \textit{(ii)} in $\mathcal H_r$, with uniqueness among radial weak solutions, and \textit{(iii)} for radial perturbations. Uniqueness for general data uses the dispersive estimate of Jia and Zhang~\cite{jia2026pointwise} (Proposition~\ref{propz12}). Our second result shows that the ground state is unique.
\begin{theorem}\label{thm:unique}
Assume \eqref{eq:hyp}. Then, for every $\vr>0$, the set $\mathcal M_\vr$ is a single orbit. More precisely, there is exactly one positive $Q_\vr\in\mathcal M_\vr$, and
\begin{align*}
\mathcal{M}_\vr=\big\{e^{i\theta}Q_\vr:\ \theta\in\R\big\} .
\end{align*}
The Lagrange multiplier $\la=\la(\vr)$ is the same for every element of $\mathcal M_\vr$, and $\vr\mapsto\la(\vr)$ is a strictly increasing bijection of $(0,\infty)$ onto itself. Moreover $Q_\vr$ is nondegenerate in the radial space: if a real-valued $w\in\mathcal H_r$ is a weak solution of
\begin{align*}
-L_aw+\la(\vr)w=(q-1)\beta\abs x^{-bq}Q_\vr^{q-2}w ,
\end{align*}
then $w=0$. Finally, writing $Q$ for the unique positive solution in $\mathcal H_r$ of \eqref{main2} at frequency $\la=1$, one has $Q_\vr=Q_{\la(\vr)}$, where
\begin{align*}
Q_\la(x)=\la^{\frac{1}{q-2}\left(1-\frac{bq}{2+2a}\right)}Q\big(\la^{\frac1{2+2a}}x\big),\qquad \big\|Q_\la\big\|_{2}^2=\la^{\gamma_q}\norm{Q}_{2}^2,\qquad \gamma_q=\frac{(N+2b)\big(\qflat-q\big)}{(q-2)(2+2a)}>0 .
\end{align*}
\end{theorem}
The nondegeneracy in Theorem~\ref{thm:unique} concerns real-valued $w$. For complex-valued functions it fails in this form, because \eqref{main2} is invariant under $v\mapsto e^{i\theta}v$, so $iQ_\vr$ lies in the kernel of the linearized operator. Together with Theorem~\ref{thm:main}\textit{(iii)}, Theorem~\ref{thm:unique} shows that the orbit $\{e^{i\theta}Q_\vr:\theta\in\R\}$ is orbitally stable.

Nondegeneracy in the full space $\mathcal H$ is the subject of \cite[Theorem~4]{shioji2016uniqueness}, whose additional hypotheses we do not verify here. The radial nondegeneracy is not used in the rest of the paper.

Uniqueness and nondegeneracy do not need $q<\qflat$. Our third result covers the whole range $2<q<2^\sharp$ and gives the best constant in \eqref{c1}. We write $\delta=\delta_q$.
\begin{theorem}\label{thm:wide}
Let $0<a<\frac{N-2}{2}$, $a<b<a+1$ and $2<q<2^\sharp$.
\begin{itemize}
\item[(i)] For every $\la>0$, \eqref{main2} has exactly one solution $v\in\mathcal H_r$ with $v\ge0$ and $v\not\equiv0$. It is positive on $\R^N\setminus\{0\}$ and nondegenerate in the radial space in the sense of Theorem~\ref{thm:unique}. It equals $Q_\la$, where $Q$ is the solution for $\la=1$ and $Q_\la$ is defined as in Theorem~\ref{thm:unique}.
\item[(ii)] The best constant in \eqref{c1} is
\begin{align*}
\C=\frac{1}{\beta(1-\delta)}\Big(\frac{1-\delta}{\delta}\Big)^{\frac{\delta q}{2}}\norm Q_2^{2-q},
\end{align*}
and equality holds in \eqref{c1} for $v\in\mathcal H\setminus\{0\}$ if and only if $v=\mu e^{i\theta}Q(t\,\cdot)$ for some $\mu,t>0$ and $\theta\in\R$.
\item[(iii)] Let $q=\qflat$. If $u_0\in\mathcal H$ and $\norm{u_0}_2<\norm Q_2$, then the maximal solution of \eqref{e1} with $u(0)=u_0$ (Proposition~\ref{propz13}) is global.
\item[(iv)] Let $\qflat<q<2^\sharp$ and $\kappa:=\frac{(1-\delta)q}{\delta q-2}$. If $u_0\in\mathcal H$ satisfies
\begin{align*}
\mathcal E(u_0)\norm{u_0}_2^{2\kappa}<\mathcal E(Q)\norm Q_2^{2\kappa}\qquad\text{and}\qquad \Da{u_0}\norm{u_0}_2^{\kappa}<\Da Q\norm Q_2^{\kappa},
\end{align*}
then the maximal solution of \eqref{e1} with $u(0)=u_0$ is global, and $\Da{u(t)}\norm{u_0}_2^{\kappa}<\Da Q\norm Q_2^{\kappa}$ for every $t\in\R$.
\end{itemize}
\end{theorem}
For $q<\qflat$, $Q$ is the function of Theorem~\ref{thm:unique}. For $q\ge\qflat$ the energy is not bounded from below on $S_\vr$, and we obtain $Q$ instead by maximizing the Weinstein functional of Section~\ref{Sy8}.

For radial solutions, the substitution $\rho=|x|^{a+1}/(a+1)$ turns $-L_a$ into the Bessel operator
\begin{align*}
\mathcal L=-\partial_\rho^2-\frac{D-1}{\rho}\,\partial_\rho\quad\text{on }L^2\big((0,\infty),\rho^{D-1}d\rho\big),\qquad D:=\frac{N}{a+1}>2,
\end{align*}
and $D$ is in general not an integer (Section~\ref{Sy1}). On radial functions, \eqref{e1} is therefore the radial INLS \eqref{eq:y7} in the dimension $D$, with the weight $\rho^{-s_q}$, $s_q=\frac{bq}{a+1}\in(0,2)$. For integer $D$, well-posedness in the energy space~\cite{guzman2017well,farah2016global}, orbital stability below the mass-critical exponent~\cite{genoud2008schrodinger} and uniqueness of the ground state~\cite{yanagida1991uniqueness} are known for the INLS, and for radial data our results extend them to a real $D>2$. Garofalo and Staffilani proved dispersive and Strichartz estimates for $\mathcal L$, as a priori estimates for data in a class of even Schwartz functions~\cite[Theorem~1.3 and Corollary~1.4]{GAROFALO2027111646}. Their well-posedness result~\cite[Theorem~1.9]{GAROFALO2027111646} concerns the unweighted nonlinearity $|u|^{p-1}u$, and it does not cover the weight $\rho^{-s_q}$, which is singular at the origin. For general data, \eqref{e1} is not an INLS in any dimension.

Two difficulties are specific to \eqref{e1}. The first is existence in the energy space. The energy method of Cazenave~\cite[Theorem~3.7.1]{cazenave2003semilinear} needs the energy space to embed in a scale of spaces $L^p(\Omega,\mu)$, $p>2$, on which the resolvents of the operator are uniformly bounded. For the Lebesgue measure the embedding fails (Section~\ref{Sy6}). In the cone variables of Section~\ref{Sy6} it holds, but there $-L_a$ carries the attractive potential $-c_0\rho^{-2}$, and we do not know whether its resolvents are uniformly bounded. We therefore use the method of Okazawa, Suzuki and Yokota~\cite{okazawa2012energy}, which needs only the triple
\begin{align*}
\mathcal H\subset L^2(\R^N)\subset\mathcal H^* .
\end{align*}
Its hypotheses follow from \eqref{c1} and from the weak continuity of $v\mapsto\int_{\R^N}|x|^{-bq}|v|^q\,dx$ on $\mathcal H$ (Proposition~\ref{propz8}).

The second difficulty is uniqueness, which we prove by Strichartz estimates and an estimate of the nonlinearity that uses no derivatives (Section~\ref{Sy3}). Since $\rho^{-s_q}$ lies in no global Lebesgue space, we split the half-line at $\rho=1$ and apply H\"older's inequality on each piece. For every $q<2^\sharp$, this gives a Lipschitz estimate in a dual Strichartz norm,
\begin{align*}
\big\|\tilde g(u_1)-\tilde g(u_2)\big\|_{L^{c}(d\mu)}\le C\,M^{q-2}\norm{u_1-u_2}_{L^{r_1}(d\mu)},\qquad \norm{u_j}_{H^1_{\mathcal L}}\le M,
\end{align*}
where $\tilde g(u)=\tilde\beta\rho^{-s_q}|u|^{q-2}u$ and the exponents $c$, $r_1$ are those of Proposition~\ref{propz4} (Lemma~\ref{lemz9}). For radial solutions, we identify the self-adjoint realization of~\cite{GAROFALO2027111646} with the Friedrichs extension of $\mathcal L$, and we extend their estimates to general data with the theorem of Keel and Tao~\cite{keel1998endpoint} (Propositions~\ref{propz2} and~\ref{propz9}). For general solutions, $-L_a$ becomes a Schr\"odinger operator with an inverse-square potential on a cone over a sphere of radius $a+1>1$, and we use the dispersive estimate of Jia and Zhang~\cite{jia2026pointwise} for such cones (Lemma~\ref{lemz27} and Proposition~\ref{propz12}). By~\cite{okazawa2012energy}, uniqueness makes the weak solutions strong and gives the conservation of the energy. When $q<\qflat$, the CKN inequality and the conservation laws bound the solution in $\mathcal H$ uniformly in time, so it is global, and Theorem~\ref{thm:main}\textit{(iii)} follows from the argument of Cazenave and Lions~\cite{cazenave1982orbital}.

We prove Theorem~\ref{thm:main}\textit{(i)} by minimization. The only dilation that preserves the mass is $v_t:=t^{N/2}v(t\,\cdot)$, and it scales the two terms of $\mathcal E$ with different powers of $t$:
\begin{align*}
\mathcal E(v_t)=\frac{t^{2+2a}}{2}\int_{\R^N}|x|^{-2a}|\nabla v|^2\,dx-\frac{\beta\,t^{\sigma}}{q}\int_{\R^N}|x|^{-bq}|v|^q\,dx,\qquad \sigma=\frac{N(q-2)}{2}+bq<2+2a .
\end{align*}
Letting $t\to0$ gives $m(\vr)<0$. Together with the weak continuity of $v\mapsto\int_{\R^N}|x|^{-bq}|v|^q\,dx$ (Lemma~\ref{lemz12}) and the strict inequality $\mathcal E(\theta v)<\theta^2\mathcal E(v)$ for $\theta>1$ (Lemma~\ref{lemz10}), this gives the compactness of every minimizing sequence. Minimizers are radial by Lemma~\ref{lemz15}. There we do not symmetrize $v$, because the Schwarz symmetrization can increase $\int_{\R^N}|x|^{-2a}|\nabla v|^2\,dx$. We write $v=|x|^aw$ instead, so that
\begin{align*}
\int_{\R^N}|x|^{-2a}|\nabla v|^2\,dx=\int_{\R^N}|\nabla w|^2\,dx-a(N-2-a)\int_{\R^N}\frac{|w|^2}{|x|^2}\,dx,
\end{align*}
and we symmetrize $|w|$, that is, we set $v^\sharp:=|x|^a|w|^*$. Since $\norm v_2^2=\int_{\R^N}|x|^{2a}|w|^2\,dx$ and the weight $|x|^{2a}$ is radially increasing, we also have $\norm{v^\sharp}_2\le\norm v_2$.

For Theorem~\ref{thm:unique}, a positive radial solution of \eqref{main2} solves an ordinary differential equation of the type studied by Shioji and Watanabe~\cite{shioji2016uniqueness}, and we check their hypotheses (Proposition~\ref{propz7}). Only the condition (B1)\textit{(iii)} at the origin depends on the radial variable. It requires
\begin{align*}
bq<1+2a\quad\text{in the variable }r=|x|,\qquad bq<1+a\quad\text{in the variable }\rho .
\end{align*}
The theory of~\cite{shioji2016uniqueness} allows a general coefficient $f$ in \eqref{eq:y22}, so we can work in $\xi=r^k$, with $k$ chosen so that neither restriction is needed. The rest of the proof is a computation: we write the auxiliary functions of~\cite{shioji2016uniqueness} explicitly, and we check that the associated Pohozaev-type function changes sign at most once.

The paper studies two equations, the evolution equation \eqref{e1} and the stationary equation \eqref{main2}. A function $e^{i\la t}v$ solves \eqref{e1} if and only if $v$ solves \eqref{main2}. So the word ``uniqueness'' has two meanings in this paper. In Theorem~\ref{thm:main}\textit{(ii)}, it means that \eqref{e1} has only one weak solution for given initial data. In Theorems~\ref{thm:unique} and~\ref{thm:wide}\textit{(i)}, it concerns the positive solutions of \eqref{main2}.

\medskip
\noindent\textbf{Notation.} For $1\le p\le\infty$, $\norm\cdot_p$ is the norm of $L^p(\R^N)$. We write $\mathcal H^*$ for the dual of $\mathcal H$, and $\langle\cdot,\cdot\rangle$ for the real duality pairing between $\mathcal H^*$ and $\mathcal H$. A subscript $r$, as in $\mathcal H_r$, denotes the subspace of radial functions. For a nonnegative measurable function $w$ vanishing at infinity, $w^*$ is its Schwarz symmetrization. The letters $C$ and $c$ denote positive constants that may change from line to line, and $C(M)$ indicates the dependence on $M$. The best constant in \eqref{c1} is always written $\C$.

The sections follow this division. Section~\ref{Sy1} contains the change of variables and the Strichartz estimates. Section~\ref{Sy2} contains the functional inequalities and the estimate of the nonlinearity. Section~\ref{Sy4} treats the stationary equation \eqref{main2}. It proves Theorem~\ref{thm:main}\textit{(i)} and  Theorem~\ref{thm:unique}. Section~\ref{Sy6} treats the evolution equation \eqref{e1}. It proves Theorem~\ref{thm:main}\textit{(ii)} and~\textit{(iii)}. Section~\ref{Sy8} proves Theorem~\ref{thm:wide}, which covers the whole range $2<q<2^\sharp$.

\section{The reduced problem and linear dispersive estimates}\label{Sy1}
For radial functions, the substitution $\rho=|x|^{a+1}/(a+1)$ turns $L_a$ into a Bessel operator on the half-line $(0,\infty)$ with the measure $\rho^{D-1}d\rho$. We use this reduction because the dispersive estimate of Garofalo and Staffilani~\cite{GAROFALO2027111646} is available for the Bessel operator.

\subsection[Coordinate transformation and transport of functionals]{Coordinate transformation and transport of functionals}

Let $N \ge 3$. For a radial function $u(x) = u(r)$ with $r = |x|$, the differential operator takes the form
\begin{align*}
L_a u = \operatorname{div}\left(|x|^{-2a}\nabla u\right) = r^{-2a}\Big(\partial_r^2 u + \frac{N-1-2a}{r} \partial_r u\Big).
\end{align*}
We define the effective dimension $D$, the Bessel order $\nu_0$, and the measure $d\mu$ on $(0, \infty)$ by
\begin{equation*}
D = \frac{N}{a+1}, \qquad \nu_0 = \frac{D-2}{2}, \qquad d\mu(\rho) = \rho^{D-1} \, d\rho.
\end{equation*}
Since $a>0$, the hypothesis $a<\frac{N-2}{2}$ is equivalent to $D>2$, and to $\nu_0>0$. Let $U$ be the transformation acting on radial functions defined by
\begin{equation*}
(Uu)(\rho) = u(r), \qquad \rho = \frac{r^{a+1}}{a+1}.
\end{equation*}
The map $C_0^{1/2}U$ is unitary from radial $L^2(\mathbb{R}^N, dx)$ onto $L^2((0,\infty), d\mu)$. Here $C_0 = \omega_{N-1}(a+1)^{D-1}$, and $\omega_{N-1}$ is the surface area of the unit sphere $\mathbb{S}^{N-1}$ in $\mathbb{R}^N$. Under this conjugation, the operator transforms as
\begin{equation}\label{eq:y1}
U L_a U^{-1} = -\mathcal{L}, \qquad \mathcal{L} = -\partial_\rho^2 - \frac{D-1}{\rho}\partial_\rho.
\end{equation}
The singular weights transform according to $|x|^{-b\theta} = (a+1)^{-s}\rho^{-s}$ with $s = \frac{b\theta}{a+1}$. Accordingly, the focusing nonlinearity becomes
\begin{equation}\label{eq:y2}
\tilde{g}(u) = \tilde{\beta}\rho^{-s_q}|u|^{q-2}u, \qquad s_q = \frac{bq}{a+1}, \qquad \tilde{\beta} = (a+1)^{-s_q}\beta.
\end{equation}

\begin{lemma}\label{lemz1}
For every radial function $u \in \mathcal{H}_r$ and every $\theta>0$, setting $\tilde{u} = Uu$ and $s = \frac{b\theta}{a+1}$, we have
\begin{align}
\int_{\mathbb{R}^N} |u|^2 \, dx &= C_0 \int_0^\infty |\tilde{u}|^2 \, d\mu, \label{eq:y3}\\
\int_{\mathbb{R}^N} \frac{|\nabla u|^2}{|x|^{2a}} \, dx &= C_0 \int_0^\infty |\partial_\rho \tilde{u}|^2 \, d\mu, \label{eq:y4}\\
\int_{\mathbb{R}^N} \frac{|u|^\theta}{|x|^{b\theta}} \, dx &= \frac{C_0}{(a+1)^s} \int_0^\infty \frac{|\tilde{u}|^\theta}{\rho^s} \, d\mu. \label{eq:y5}
\end{align}
In particular, $U$ preserves the $L^2$-mass and the weighted Dirichlet energy up to the factor $C_0$, and the weighted $L^\theta$ term up to the factor $C_0(a+1)^{-s}$.
\end{lemma}

\begin{proof}
Write $u(x)=\phi(r)$, $r=|x|$. Mollifying with a radial kernel shows that the profile $\phi$ belongs to $H^1_{\rm loc}(0,\infty)$ and that $\nabla u(x)=\phi'(r)\frac{x}{|x|}$ for a.e.\ $x$.  Since $\rho\mapsto r=((a+1)\rho)^{\frac1{a+1}}$ is a smooth diffeomorphism of $(0,\infty)$, the function $\tilde u$ belongs to $H^1_{\rm loc}(0,\infty)$, and the chain rule holds for weak derivatives. Since $dx=\omega_{N-1}r^{N-1}dr$ and $d\rho=r^a\,dr$,
\begin{align*}
dx = \omega_{N-1} r^{N-1-a} \, d\rho = \omega_{N-1} (a+1)^{D-1} \rho^{D-1} \, d\rho = C_0 \, d\mu,\qquad
\partial_\rho \tilde{u}(\rho) = r^{-a} \phi'(r) = |x|^{-a} \phi'(r),
\end{align*}
which give \eqref{eq:y3} and, with $|\nabla u(x)| = |\phi'(r)|$, \eqref{eq:y4}. Finally, substituting
\[
|x|^{-b\theta} = r^{-b\theta} = ((a+1)\rho)^{-\frac{b\theta}{a+1}} = (a+1)^{-s}\rho^{-s}
\]
yields \eqref{eq:y5}.\qed
\end{proof}
We write $\partial = \partial_\rho$ and let $\partial^*$ be its formal adjoint in $L^2(d\mu)$. For any test function $w \in C_c^\infty(0, \infty)$, integration by parts gives
\begin{align*}
\partial^* w = -\frac{1}{\rho^{D-1}}\partial_\rho\left(\rho^{D-1}w\right) = -w' - \frac{D-1}{\rho}w,
\end{align*}
and the factorization $\mathcal{L} = \partial^*\partial$ on $C_c^\infty(0, \infty)$ follows. From now on $\mathcal{L}$ denotes the Friedrichs extension of the operator $\partial^*\partial$ defined on $C_c^\infty(0,\infty)$. It is the nonnegative self-adjoint operator on $L^2(d\mu)$ associated with the closure of the quadratic form $w\mapsto\int_0^\infty|\partial w|^2\dmu$. We write $H^1_{\mathcal{L}}$ for the form domain of $\mathcal{L}$, that is, the completion of $C_c^\infty(0,\infty)$ under the norm
\begin{equation*}
\|f\|_{H^{1}_{\mathcal{L}}} = \|f\|_{L^2(d\mu)} + \|\partial f\|_{L^2(d\mu)}.
\end{equation*}

\subsection{The reduced evolution equation and Strichartz estimates}

Since $\mathcal{L}\ge0$ is self-adjoint, $-i\mathcal{L}$ generates a unitary group $e^{-it\mathcal{L}}$ on $L^2(d\mu)$. The next two lemmas collect the correspondence between the original and the reduced problem.

\begin{lemma}\label{lemz2}
Let $D>2$, and let $V$ be the space of functions $\phi\in H^1_{\rm loc}(0,\infty)$ with
\begin{align*}
\norm{\phi}_V^2:=\int_0^\infty\big(\abs{\phi'}^2+\abs{\phi}^2\big)\dmu<\infty .
\end{align*}
Then $C_c^\infty(0,\infty)$ is dense in $V$. In particular $V=H^1_{\mathcal L}$, with equivalent norms.
\end{lemma}
\begin{proof}
We first cut off at infinity. Fix $\zeta\in C^\infty(\R)$ with $0\le\zeta\le1$, $\zeta=0$ on $(-\infty,1]$, $\zeta=1$ on $[2,\infty)$ and $\abs{\zeta'}\le2$. For $\phi\in V$ and $R>1$ put $\phi_R:=(1-\zeta(\cdot/R))\phi$. Then $\phi-\phi_R\to0$ and $\phi'-\phi_R'-\phi\,\zeta'(\cdot/R)/R\to0$ in $L^2(d\mu)$ by dominated convergence, while
\[
\norm{\phi\,\zeta'(\cdot/R)/R}_{L^2(d\mu)}\le\frac2R\norm\phi_{L^2(d\mu)}.
\]
Hence $\phi_R\to\phi$ in $V$.

Next we cut off near the origin. Let $\phi\in V$. It is continuous on $(0,\infty)$ because $\phi\in H^1_{\rm loc}(0,\infty)$. By the Cauchy--Schwarz inequality, for $0<\rho<\rho_0$,
\begin{align*}
\abs{\phi(\rho)}\le\abs{\phi(\rho_0)}+\int_\rho^{\rho_0}\abs{\phi'(t)}\,dt
\le\abs{\phi(\rho_0)}+\delta(\rho_0)\Big(\int_\rho^{\infty}t^{1-D}\,dt\Big)^{1/2}
=\abs{\phi(\rho_0)}+\frac{\delta(\rho_0)}{\sqrt{D-2}}\,\rho^{\frac{2-D}{2}},
\end{align*}
where
\[
\delta(\rho_0)^2:=\int_0^{\rho_0}\abs{\phi'}^2\dmu\to0
\]
as $\rho_0\to0$. Put $\zeta_\ep:=\zeta(\cdot/\ep)$. For $2\ep\le\rho_0$ we obtain
\begin{align*}
\int_0^\infty\abs{\phi}^2\abs{\zeta_\ep'}^2\dmu
&\le\frac{8}{\ep^2}\int_\ep^{2\ep}\Big(\abs{\phi(\rho_0)}^2+\frac{\delta(\rho_0)^2}{D-2}\rho^{2-D}\Big)\rho^{D-1}\,d\rho\\
&\le\frac{2^{D+3}}{D}\abs{\phi(\rho_0)}^2\ep^{D-2}+\frac{12}{D-2}\,\delta(\rho_0)^2 .
\end{align*}
Since $D>2$, letting first $\ep\to0$ and then $\rho_0\to0$ shows that the left-hand side tends to $0$. Together with $\zeta_\ep\phi\to\phi$ and $\zeta_\ep\phi'\to\phi'$ in $L^2(d\mu)$, which hold by dominated convergence, this gives $\zeta_\ep\phi\to\phi$ in $V$.

It follows from the two cut-offs that the functions in $V$ with compact support in $(0,\infty)$ are dense in $V$. Let $\psi$ be such a function, with support in $[\ep,2R]$. On $[\ep/2,4R]$ the measures $d\mu$ and $d\rho$ are comparable. So the standard mollifications of $\psi$ belong to $C_c^\infty(0,\infty)$ and converge to $\psi$ in $V$. This proves the density. By the definition of $\norm\cdot_{H^1_{\mathcal L}}$, the elementary inequalities
\[
\norm\phi_V\le\norm\phi_{H^1_{\mathcal L}}\le\sqrt2\,\norm\phi_V
\]
hold for $\phi\in C_c^\infty(0,\infty)$.  Since $V$ is complete, the two closures coincide, and $V=H^1_{\mathcal L}$.\qed
\end{proof}

We now make precise what a solution of \eqref{e1} is. Let $\mathcal Y$ be $\mathcal H$ or $\mathcal H_r$, and let $L^2_{\mathcal Y}$ be $L^2(\R^N)$ or its subspace $L^2_{\rm rad}(\R^N)$ of radial functions. As in \cite[Section~3.1]{cazenave2003semilinear}, we identify $L^2_{\mathcal Y}$ with a subspace of $\mathcal Y^*$ through the pairing
\[
\langle u,\varphi\rangle=\mathrm{Re}\int_{\R^N}u\bar\varphi\,dx.
\]
We define $-L_a\colon\mathcal Y\to\mathcal Y^*$ by
\begin{align*}
\langle -L_au,\varphi\rangle:=\mathrm{Re}\int_{\R^N}|x|^{-2a}\nabla u\cdot\overline{\nabla\varphi}\,dx .
\end{align*}
By Lemma~\ref{lemz11}, $u\mapsto\beta|x|^{-bq}|u|^{q-2}u$ maps $\mathcal Y$ into $\mathcal Y^*$ for $q\le2^\sharp$.

\begin{definition}\label{def:weak}
Let $I$ be an interval. We say that $u$ is a \emph{weak solution} of \eqref{e1} in $\mathcal Y$ on $I$ if
\begin{align*}
u\in L^\infty(I;\mathcal Y)\cap W^{1,\infty}(I;\mathcal Y^*)
\end{align*}
and
\begin{align*}
i\partial_tu+L_au+\beta|x|^{-bq}|u|^{q-2}u=0\qquad\text{in }\mathcal Y^*,\ \text{for a.e.\ }t\in I .
\end{align*}
If, in addition, $u\in C(I;\mathcal Y)\cap C^1(I;\mathcal Y^*)$, we say that $u$ is a \emph{strong solution}. When $\mathcal Y$ is not mentioned, $\mathcal Y=\mathcal H$. Weak and strong solutions of the reduced equation \eqref{eq:y7} below are defined in the same way, with $\mathcal Y$ replaced by $H^1_{\mathcal L}$ and the equation replaced by $i\partial_tu=\mathcal Lu-\tilde g(u)$ in $(H^1_{\mathcal L})^*$.
\end{definition}

\begin{lemma}\label{lemz3}
The map $U\colon\mathcal{H}_r\to H^{1}_{\mathcal{L}}$ is an isomorphism, and for $v\in\mathcal H_r$
\begin{equation*}
\norm{v}_{\mathcal H}^2=C_0\big(\norm{Uv}_{L^2(d\mu)}^2+\norm{\partial(Uv)}_{L^2(d\mu)}^2\big),\qquad
\mathcal{E}(v) = C_0 \mathcal{E}_{\mathcal{L}}(Uv),
\end{equation*}
where
\begin{equation*}
\mathcal{E}_{\mathcal{L}}(u) := \frac{1}{2}\int_0^\infty |\partial u|^2 \, d\mu - \frac{\tilde{\beta}}{q}\int_0^\infty \rho^{-s_q}|u|^q \, d\mu,
\end{equation*}
with $\tilde\beta$ as in \eqref{eq:y2}. Moreover, let $I$ be an interval. Then $u$ is a weak (respectively strong) solution of \eqref{e1} in $\mathcal H_r$ on $I$ if and only if $Uu$ is a weak (respectively strong) solution on $I$, in the sense of Definition~\ref{def:weak}, of
\begin{equation}\label{eq:y7}
i\partial_t u = \mathcal{L}u - \tilde{g}(u), \qquad \tilde{g}(u) = \tilde{\beta}\rho^{-s_q}|u|^{q-2}u.
\end{equation}
In particular, $v\in\mathcal M_\vr$ if and only if $Uv$ minimizes $\mathcal E_{\mathcal L}$ on
\[
\{w\in H^1_{\mathcal L}:\ \norm{w}^2_{L^2(d\mu)}=\vr^2/C_0\}.
\]
\end{lemma}
\begin{proof}The norm identity follows from \eqref{eq:y3} and \eqref{eq:y4}. By the proof of Lemma~\ref{lemz1}, $Uv\in H^1_{\rm loc}(0,\infty)$ for $v\in\mathcal H_r$. So the norm identity and Lemma~\ref{lemz2} show that $U$ maps $\mathcal H_r$ into $V=H^1_{\mathcal L}$, and that its range is closed. The range contains $C_c^\infty(0,\infty)$, the image of the radial functions in $C_c^\infty(\R^N\setminus\{0\})$.  Since $C_c^\infty(0,\infty)$ is dense in $H^1_{\mathcal L}$, the map $U$ is onto.    The identity for the energy follows from \eqref{eq:y4} and \eqref{eq:y5} with $\theta=q$. Differentiating it, and the identity $\norm v_2^2=C_0\norm{Uv}^2_{L^2(d\mu)}$, in a direction $\varphi\in\mathcal H_r$ gives
\begin{align*}
\mathcal E'(v)\varphi=C_0\,\mathcal E_{\mathcal L}'(Uv)\,U\varphi,\qquad \mathrm{Re}\int_{\R^N}v\bar\varphi\,dx=C_0\,\mathrm{Re}\int_0^\infty Uv\,\overline{U\varphi}\,d\mu .
\end{align*}
So $U$ extends by duality to an isomorphism of $(\mathcal H_r)^*$ onto $(H^1_{\mathcal L})^*$ that is compatible with these pairings. The weak form of \eqref{e1} is $i\partial_tu=\mathcal E'(u)$ in $(\mathcal H_r)^*$, and the weak form of \eqref{eq:y7} is $i\partial_t\tilde u=\mathcal E_{\mathcal L}'(\tilde u)$ in $(H^1_{\mathcal L})^*$. Hence the two notions of solution correspond under $U$. The last assertion follows from the identities for the norms and the energy and the bijectivity of $U$.\qed
\end{proof}

\begin{prop}\label{propz2}
Let $D > 2$. A pair $(\mathsf q, \mathsf r)$ is called $D$-admissible if $2 \le \mathsf r \le r_{\max} := \frac{2D}{D-2}$ and
\begin{equation}\label{eq:y8}
\frac{2}{\mathsf q} = D\left( \frac{1}{2} - \frac{1}{\mathsf r} \right).
\end{equation}
Then, for any $D$-admissible pairs $(\mathsf q, \mathsf r)$ and $(\tilde{\mathsf q}, \tilde{\mathsf r})$ and any $T \in (0, \infty]$, the following hold.
\begin{itemize}
\item[(i)] For every $\varphi \in L^2(d\mu)$,
\begin{equation*}
\| e^{-it\mathcal{L}} \varphi \|_{L_t^{\mathsf q}([0, T]; L^{\mathsf r}(d\mu))} \le C \|\varphi\|_{L^2(d\mu)}, \qquad \| e^{-it\mathcal{L}} \varphi \|_{L^2(d\mu)} = \|\varphi\|_{L^2(d\mu)}.
\end{equation*}
\item[(ii)] For every $F \in L_t^{\tilde{\mathsf q}'}([0, T]; L^{\tilde{\mathsf r}'}(d\mu))$, the Duhamel operator
\[
\Phi_F(t) := \int_0^t e^{-i(t-\tau)\mathcal L} F(\tau)\, d\tau
\]
satisfies
\begin{equation*}
\| \Phi_F \|_{L_t^{\mathsf q}([0, T]; L^{\mathsf r}(d\mu))} \le C \| F \|_{L_t^{\tilde{\mathsf q}'}([0, T]; L^{\tilde{\mathsf r}'}(d\mu))}.
\end{equation*}
\end{itemize}
The constant $C > 0$ depends only on $D$, $\mathsf q$, $\mathsf r$, $\tilde{\mathsf q}$ and $\tilde{\mathsf r}$, and is independent of $T$.
\end{prop}
The endpoint pair $(2,r_{\max})$ is included for completeness. It is not used below.

\begin{proof}For data in a class of even Schwartz functions and for non-endpoint pairs, these estimates are \cite[Theorem~1.3 and Corollary~1.4]{GAROFALO2027111646}. We need them for general data in $L^2(d\mu)$, so we derive them from the dispersive estimate of~\cite{GAROFALO2027111646}.
The operator $\mathcal{L}$ is the Bessel operator $-\partial_\rho^2 - \frac{D-1}{\rho}\partial_\rho$ on $L^2((0, \infty), d\mu)$. It corresponds to the operator $-\mathcal{B}_{D-1}$ of~\cite{GAROFALO2027111646}. We first check that $\mathcal L$ is the self-adjoint realization used there. In \cite[(1.9)--(1.11)]{GAROFALO2027111646},
\[
\mathcal B_{\alpha}=\partial_x^2+\frac{\alpha}{x}\partial_x
\]
is self-adjoint on $L^2(x^{\alpha}dx)$ without boundary condition when $\alpha\ge3$. For $-1<\alpha<3$ it is made self-adjoint by imposing the Neumann condition $\lim_{x\to0^+}x^{\alpha}\partial_xu=0$. Here $\alpha=D-1>1$. For $D\ge4$ the origin is in the limit-point case. Then $\mathcal B_{D-1}$ is essentially self-adjoint on $C_c^\infty(0,\infty)$, and there is nothing to check. For $2<D<4$ the origin is in the limit-circle case, and the realization of~\cite{GAROFALO2027111646} is selected by the Neumann condition
\begin{align*}
\lim_{\rho \to 0^+} \rho^{D-1} \partial_\rho u = 0 .
\end{align*}
The domain of the Friedrichs extension $\mathcal L$ is contained in the maximal domain and in the form domain $H^1_{\mathcal L}$. Let $u\in\mathcal D(\mathcal L)$. Then $(\rho^{D-1}u')'=-\rho^{D-1}\mathcal Lu$, and
\begin{align*}
\int_0^1\rho^{D-1}|\mathcal Lu|\,d\rho\le\mu((0,1))^{1/2}\norm{\mathcal Lu}_{L^2(d\mu)}<\infty,
\end{align*}
so $\rho^{D-1}u'(\rho)$ has a limit $\tau_0$ as $\rho\to0^+$. If $\tau_0\ne0$, then
\[
|u'(\rho)|\ge\frac{|\tau_0|}2\rho^{1-D}
\]
near the origin. Hence
\[
\int_0\rho^{D-1}|u'|^2\,d\rho\ge\frac{\tau_0^2}4\int_0\rho^{1-D}\,d\rho=\infty
\]
because $D>2$, which contradicts $u\in H^1_{\mathcal L}$. So $\tau_0=0$, that is, $u$ satisfies the Neumann condition. (This is the characterization of the Friedrichs extension by the principal solution, here the constant function $1$, see~\cite{kalf1978characterization}.) Thus $\mathcal L$ is a restriction of the self-adjoint realization of~\cite{GAROFALO2027111646}. A self-adjoint operator has no proper self-adjoint extension, so the two coincide, and $e^{-it\mathcal L}$ is the operator $S_{D-1}(t)$ there.

By \cite[Proposition~3.1]{GAROFALO2027111646}, $e^{-it\mathcal{L}}$ is unitary on $L^2(d\mu)$, and by \cite[Proposition~3.4]{GAROFALO2027111646}, applied with their parameter $D-1>1$,
\begin{align*}
\big\|e^{-i(t-s)\mathcal L}f\big\|_{L^\infty(0,\infty)}\le C|t-s|^{-\frac D2}\norm f_{L^1(d\mu)},\qquad t\ne s ,
\end{align*}
first for $f\in\mathcal S^+$, the restrictions to $(0,\infty)$ of even Schwartz functions, and then by density for $f\in L^1(d\mu)\cap L^2(d\mu)$. These are the energy estimate and the untruncated decay estimate of~\cite[(1) and (2)]{keel1998endpoint} for $U(t)=e^{-it\mathcal L}$, $H=L^2(d\mu)$ and $\sigma=\frac D2>1$. The $D$-admissible pairs are exactly the sharp $\sigma$-admissible pairs of~\cite[Definition~1.1]{keel1998endpoint}, including the endpoint $(2,\frac{2D}{D-2})$. Hence~\cite[Theorem~1.2]{keel1998endpoint} gives \textit{(i)}. Its retarded estimate~\cite[(7)]{keel1998endpoint}, applied to $F\mathbf 1_{[0,T]}$, gives \textit{(ii)}.\qed
\end{proof}

\section{Functional inequalities and the nonlinear estimate}\label{Sy2}
This section collects the estimates on $((0,\infty),d\mu)$ used in the rest of the paper. We first prove the functional inequalities. Then we estimate the nonlinearity and find the exponents for which the estimate closes.
\subsection[Hardy and Sobolev inequalities]{Hardy and Sobolev inequalities}
We prove a Hardy inequality and a Sobolev inequality on $((0,\infty),d\mu)$, and deduce the embeddings of $H^1_{\mathcal{L}}$ into $L^P(d\mu)$ used later.
\begin{lemma}\label{lemz5}
Let $1\le p<D$. Then for $v\in C_c^{\infty}(0, \infty)$,
\begin{equation}\label{eq:y10}
\norm{\frac{v}{\rho}}_{L^p(d\mu)}\le \frac{p}{D-p}\norm{\partial v}_{L^p(d\mu)}.
\end{equation}
\end{lemma}
\begin{proof}Let $v \in C_c^\infty(0,\infty)$ and $\rho > 0$. Since $v$ is compactly supported, the fundamental theorem of calculus and the chain rule yield
\begin{equation*}
|v(\rho)|^p = - \int_\rho^\infty \frac{d}{dt}\big(|v(t)|^p\big) \, dt \le p \int_\rho^\infty |v(t)|^{p-1} |v'(t)| \, dt.
\end{equation*}
Multiplying both sides by $\rho^{D-1-p}$, integrating over $(0,\infty)$ and using Fubini's theorem, we obtain
\begin{align*}
\int_0^\infty \rho^{D-1-p} |v(\rho)|^p \, d\rho
&\le p \int_0^\infty |v(t)|^{p-1} |v'(t)| \left( \int_0^t \rho^{D-1-p} \, d\rho \right) dt \\
&= \frac{p}{D-p} \int_0^\infty t^{D-p} |v(t)|^{p-1} |v'(t)| \, dt,
\end{align*}
where the inner integral converges because $D - p > 0$.

Using $d\mu(t) = t^{D-1} dt$ and $t^{D-p} = t^{-(p-1)} t^{D-1}$, we rewrite the estimate as
\begin{align*}
\int_0^\infty \left( \frac{|v(\rho)|}{\rho} \right)^p d\mu(\rho)
&\le \frac{p}{D-p} \int_0^\infty \left( \frac{|v(t)|}{t} \right)^{p-1} |v'(t)| \, d\mu(t).
\end{align*}
If $\|v/\rho\|_{L^p(d\mu)} = 0$, there is nothing to prove. Otherwise, Hölder's inequality on the right-hand side, with conjugate exponents $\frac{p}{p-1}$ and $p$, turns the last estimate into
\begin{equation*}
\left\| \frac{v}{\rho} \right\|_{L^p(d\mu)}^p \le \frac{p}{D-p} \left\| \frac{v}{\rho} \right\|_{L^p(d\mu)}^{p-1} \|\partial v\|_{L^p(d\mu)}.
\end{equation*}
Dividing both sides by $\|v/\rho\|_{L^p(d\mu)}^{p-1} < \infty$ gives \eqref{eq:y10}.\qed
\end{proof}

\begin{lemma}\label{lemz6}
Let
\begin{align*}
2\le \mathsf r<D\qquad\text{and}\qquad \frac{1}{P}=\frac{1}{\mathsf r}-\frac{1}{D}.
\end{align*}
Then there exists a constant $C = C(D,\mathsf r) > 0$ such that
\begin{equation*}
\|v\|_{L^P(d\mu)} \le C \|\partial v\|_{L^\mathsf r(d\mu)}
\end{equation*}
for all $v \in C_c^\infty(0,\infty)$.
\end{lemma}

\begin{proof}Let $v \in C_c^\infty(0,\infty)$ and $\rho > 0$. The compact support of $v$ and the fundamental theorem of calculus yield
\begin{equation*}
|v(\rho)| \le \int_\rho^\infty |v'(t)|\, dt.
\end{equation*}
Inserting the weight $1 = t^{-(D-1)/\mathsf r} t^{(D-1)/\mathsf r}$ and applying Hölder's inequality with conjugate exponent $\mathsf r' = \frac{\mathsf r}{\mathsf r-1}$, we obtain
\begin{align}\label{eq:y11}
|v(\rho)|
&\le \left( \int_\rho^\infty t^{-\frac{(D-1)\mathsf r'}{\mathsf r}} \, dt \right)^{1/\mathsf r'} \left( \int_\rho^\infty |v'(t)|^\mathsf r t^{D-1} \, dt \right)^{1/\mathsf r} \notag \\
&= \left( \int_\rho^\infty t^{-\frac{D-1}{\mathsf r-1}} \, dt \right)^{\frac{\mathsf r-1}{\mathsf r}} \|\partial v\|_{L^\mathsf r(d\mu)}.
\end{align}
The integral over $t$ converges since $\mathsf r < D$ implies $\frac{D-1}{\mathsf r-1} > 1$. Evaluating the integral gives
\begin{equation*}
\left( \int_\rho^\infty t^{-\frac{D-1}{\mathsf r-1}} \, dt \right)^{\frac{\mathsf r-1}{\mathsf r}}
= \left( \frac{\mathsf r-1}{D-\mathsf r} \rho^{-\frac{D-\mathsf r}{\mathsf r-1}} \right)^{\frac{\mathsf r-1}{\mathsf r}}
= C(D,\mathsf r)\, \rho^{-\frac{D-\mathsf r}{\mathsf r}}.
\end{equation*}
Substituting this into \eqref{eq:y11} and taking the supremum over $\rho > 0$ yields the radial Strauss-type decay estimate
\begin{equation}\label{eq:y12}
\sup_{\rho > 0} \left( \rho^{\frac{D-\mathsf r}{\mathsf r}} |v(\rho)| \right) \le C \|\partial v\|_{L^\mathsf r(d\mu)}.
\end{equation}

Next, note that
\begin{align*}
\frac{1}{P} = \frac{1}{\mathsf r} - \frac{1}{D} = \frac{D-\mathsf r}{\mathsf rD},\qquad\text{so that}\qquad P = \frac{\mathsf rD}{D-\mathsf r} > \mathsf r\qquad\text{and}\qquad P - \mathsf r = \frac{\mathsf r^2}{D-\mathsf r} > 0.
\end{align*}
This gives the identity
\begin{equation*}
\frac{D-\mathsf r}{\mathsf r}(P - \mathsf r) = \mathsf r.
\end{equation*}
We decompose $|v(\rho)|^P$ as
\begin{equation*}
|v(\rho)|^P = \left( \rho^{\frac{D-\mathsf r}{\mathsf r}} |v(\rho)| \right)^{P-\mathsf r} \left( \frac{|v(\rho)|}{\rho} \right)^\mathsf r.
\end{equation*}
Integrating both sides over $(0, \infty)$ with respect to $d\mu$ and applying \eqref{eq:y12}, we obtain
\begin{align*}
\|v\|_{L^P(d\mu)}^P
&\le \sup_{\rho > 0} \left( \rho^{\frac{D-\mathsf r}{\mathsf r}} |v(\rho)| \right)^{P-\mathsf r} \int_0^\infty \left( \frac{|v(\rho)|}{\rho} \right)^\mathsf r d\mu(\rho) \\
&\le C^{P-\mathsf r} \|\partial v\|_{L^\mathsf r(d\mu)}^{P-\mathsf r} \left\| \frac{v}{\rho} \right\|_{L^\mathsf r(d\mu)}^\mathsf r.
\end{align*}
Finally, Lemma~\ref{lemz5} with $p = \mathsf r < D$ gives
\begin{equation*}
\left\| \frac{v}{\rho} \right\|_{L^\mathsf r(d\mu)} \le C_H \|\partial v\|_{L^\mathsf r(d\mu)},
\end{equation*}
with $C_H=\frac{\mathsf r}{D-\mathsf r}$, and therefore
\begin{equation*}
\|v\|_{L^P(d\mu)}^P \le C' \|\partial v\|_{L^\mathsf r(d\mu)}^P.
\end{equation*}
Taking the $P$-th root of both sides completes the proof.\qed
\end{proof}
\begin{co}\label{corz5}
Let  $2\le P\le\frac{2D}{D-2}$. There exists a constant $C>0$ such that, for all $u\in H^1_{\mathcal{L}}$,
\[
\norm{u}_{L^P(d\mu)}\le C\norm{u}_{H^{1}_{\mathcal{L}}}
\qquad \text{and} \qquad
\norm{\partial u}_{L^2(d\mu)}=\norm{\mathcal{L}^{1/2}u}_{L^2(d\mu)}.
\]
\end{co}
\begin{proof} The identity is the second representation theorem~\cite[Theorem~VI.2.23]{kato1995perturbation}, because $H^1_{\mathcal L}$ is the domain of the closed form $w\mapsto\int_0^\infty\abs{\partial w}^2\dmu$ of $\mathcal L$. Next, Lemma~\ref{lemz6} with $\mathsf r=2<D$ gives
\[
\norm{w}_{L^{2D/(D-2)}(d\mu)}\le C\norm{\partial w}_{L^2(d\mu)}
\]
for $w\in C_c^\infty(0,\infty)$. Let $u\in H^1_{\mathcal L}$, and choose $u_n\in C_c^\infty(0,\infty)$ with $u_n\to u$ in $H^1_{\mathcal L}$. Applying this inequality to $u_n-u_m$ shows that $(u_n)$ is a Cauchy sequence in $L^{2D/(D-2)}(d\mu)$. Its limit coincides a.e.\ with the $L^2$-limit $u$, so the inequality holds for $u$.

Finally, for $P$ as in the statement, write
\[
\frac1P=\frac{1-\theta}2+\theta\frac{D-2}{2D}
\]
with $\theta\in[0,1]$. By interpolation,
\begin{align*}
\norm u_{L^P}\le\norm u_{L^2}^{1-\theta}\norm u_{L^{2D/(D-2)}}^{\theta}
\le\norm u_{L^2}^{1-\theta}\big(C\norm{\partial u}_{L^2}\big)^{\theta}
\le C^{\theta}\norm u_{H^1_\mathcal{L}}.
\end{align*}
\qed
\end{proof}

\subsection{The nonlinear estimate and the admissible exponents}\label{Sy3}
In this subsection, we estimate the nonlinearity $\rho^{-s}G(u)$, $G(u):=|u|^{q-2}u$, in a dual Strichartz norm $L^c(d\mu)$, without derivatives. We also determine the exponents for which the estimate closes. The weight $\rho^{-s}$ belongs to no global Lebesgue space, but with
$\Omega_1=(0,1)$, $\Omega_2=(1,\infty)$ and any $\ga_1<\frac Ds<\ga_2$,
\begin{equation}\label{eq:y140}
\norm{\rho^{-s}}_{L^{\ga_1}(\Omega_1,d\mu)}=(D-s\ga_1)^{-1/\ga_1},\qquad
\norm{\rho^{-s}}_{L^{\ga_2}(\Omega_2,d\mu)}=(s\ga_2-D)^{-1/\ga_2},
\end{equation}
both finite (we also allow $\ga_2=\infty$, and then $\norm{\rho^{-s}}_{L^\infty(\Omega_2)}=1$). Hence H\"older's inequality on each region puts the whole weight into the factor $\norm{\rho^{-s}}_{L^{\gamma_i}(\Omega_i,d\mu)}$. The norms of $u$ that appear are unweighted.
\begin{prop}\label{propz4}
Let $0<a<\frac{N-2}{2}$, $a<b<a+1$, $q>2$ and $s:=s_q=\frac{bq}{a+1}$.  There exist exponents $c, r_1, \gamma_1, \gamma_2, P_1, P_2$ satisfying
\begin{equation*}
\frac1c \in \Big[\frac12, \frac{D+2}{2D}\Big), \quad
2 \le r_1 < r_{\max}, \quad
\gamma_1 < \frac Ds < \gamma_2 \le \infty,
\end{equation*}
\begin{equation*}
2 \le P_i \le \frac{2D}{D-2}, \quad
\frac1c = \frac{1}{\gamma_i} + \frac{q-2}{P_i} + \frac{1}{r_1}, \qquad i=1,2,
\end{equation*}
if and only if $q<2^\sharp$, where $2^\sharp=\frac{2N}{N+2b-2a-2}$ is the exponent of Proposition~\ref{propz1}, or equivalently,
\begin{equation}\label{eq:y160}
s + (q-2)\frac{D-2}{2} < 2 .
\end{equation}
Moreover, $\gamma_1>1$ and
\begin{equation}\label{eq:y170}
\chi := \frac1c - \frac{1}{r_1} < \frac2D .
\end{equation}
\end{prop}
\begin{proof}
For $i\in\{1,2\}$, the last condition in the statement reads
\begin{equation*}
\frac{1}{\gamma_i} = \chi - \frac{q-2}{P_i}, \qquad \text{where } \chi := \frac1c - \frac{1}{r_1}.
\end{equation*}
Since $\frac1c \in [\frac12, \frac{D+2}{2D})$ and $\frac{1}{r_1} \in (\frac{D-2}{2D}, \frac12]$, the number $\chi$ takes every value in $[0, \frac2D)$.
For fixed $\chi$, as $P_i$ runs over $[2, \frac{2D}{D-2}]$, the number $\frac{1}{\gamma_i}$ runs over the interval
\begin{equation*}
I_\chi := \left[ \chi - \frac{q-2}{2}, \; \chi - \frac{(q-2)(D-2)}{2D} \right].
\end{equation*}
The requirement $\gamma_1 < \frac Ds < \gamma_2 \le \infty$ is equivalent to
\[
\frac{1}{\gamma_2} < \frac sD < \frac{1}{\gamma_1}
\]
with $\frac{1}{\gamma_2} \ge 0$. This holds exactly when $\frac sD$ lies in the interior of $I_\chi \cap [0,\infty)$, that is,
\begin{equation}\label{e7}
\frac sD + \frac{(q-2)(D-2)}{2D} < \chi < \frac sD + \frac{q-2}{2}.
\end{equation}
Because $D > 2$ and $q > 2$, we have $\frac{(q-2)(D-2)}{2D} < \frac{q-2}{2}$, so the interval in \eqref{e7} is nonempty. Moreover, its left endpoint is positive since $s > 0$.
Therefore, a value $\chi\in[0, \frac2D)$ satisfying \eqref{e7} exists if and only if the left endpoint of \eqref{e7} is less than $\frac2D$. Multiplying by $D$ yields \eqref{eq:y160}. For any such choice, $\chi<\frac2D$, which is \eqref{eq:y170}, and $\frac{1}{\gamma_1} \le \chi < \frac2D<1$, so $\gamma_1 > 1$. The bound $\frac1c < \frac{D+2}{2D} < 1$ also ensures $1 < c < \infty$.

Using $D-2=\frac{N-2a-2}{a+1}$ and $s=\frac{bq}{a+1}$, we multiply \eqref{eq:y160} by $a+1$ and write it as
\begin{align*}
bq+(q-2)\,\frac{N-2a-2}{2}<2(a+1),
\end{align*}
which is equivalent to $q(N+2b-2a-2)<2N$, that is, to $q<2^{\sharp}$.\qed
\end{proof}

The next lemma is the only estimate of the nonlinearity used for the evolution problem. Recall that $\tilde g(u)=\tilde\beta\rho^{-s_q}G(u)$.

\begin{lemma}\label{lemz9}
Let $a<b<a+1$ and $2<q<2^\sharp$, and let $c$, $r_1$ be exponents given by Proposition~\ref{propz4} with $s=s_q$. Let $u_1,u_2\in H^1_{\mathcal L}$ with
\[
\norm{u_1}_{H^1_{\mathcal L}}, \norm{u_2}_{H^1_{\mathcal L}}\le M.
\]
Then
\begin{equation}\label{eq:y34}
\big\|\tilde g(u_1)-\tilde g(u_2)\big\|_{L^{c}(d\mu)}
\le C\,M^{\,q-2}\,\norm{u_1-u_2}_{L^{r_1}(d\mu)} ,
\end{equation}
with $C$ independent of $u_1$, $u_2$ and $M$. In particular,
\[
\norm{\tilde g(u)}_{L^c(d\mu)}\le C\norm u_{H^1_{\mathcal L}}^{q-1}
\]
for every $u\in H^1_{\mathcal L}$.
\end{lemma}

\begin{proof}
The function $G(z)=|z|^{q-2}z$ is $C^1$ and satisfies $|G'(z)|\le (q-1)|z|^{q-2}$. By the mean value theorem, applied pointwise along the segment between $u_1(\rho)$
and $u_2(\rho)$,
\begin{equation}\label{eq:y35}
\abs{G(u_1)-G(u_2)}\le(q-1)\big(\abs{u_1}^{q-2}+\abs{u_2}^{q-2}\big)\abs{u_1-u_2}.
\end{equation}
Multiplied by $\tilde\beta\rho^{-s_q}$, this becomes a pointwise estimate for $\tilde{g}(u_1)-\tilde g(u_2)$. By H\"older's inequality on $\Omega_i$ with the exponents $(\gamma_i,\frac{P_i}{q-2},r_1)$ of Proposition~\ref{propz4},
\begin{align*}
\big\|\tilde g(u_1)-\tilde g(u_2)\big\|_{L^c(\Omega_i)}
\le \tilde\beta(q-1)\,\norm{\rho^{-s_q}}_{L^{\ga_i}(\Omega_i)}
\Big(\norm{u_1}^{q-2}_{L^{P_i}(d\mu)}+\norm{u_2}^{q-2}_{L^{P_i}(d\mu)}\Big)
\norm{u_1-u_2}_{L^{r_1}(d\mu)} ,
\end{align*}
where the weight norms are finite by \eqref{eq:y140}. By Corollary
\ref{corz5},
\[
\norm{u_j}_{L^{P_i}(d\mu)}\le C\norm{u_j}_{H^1_{\mathcal L}}\le CM
\]
for $j=1,2$. Adding the estimates on $\Omega_1$ and $\Omega_2$ gives \eqref{eq:y34}. The last bound follows with $u_1=u$, $u_2=0$ and $\norm u_{L^{r_1}(d\mu)}\le C\norm u_{H^1_{\mathcal L}}$, again by Corollary~\ref{corz5}.\qed
\end{proof}

\section{The stationary problem}\label{Sy4}

In this section we study the stationary equation \eqref{main2}. We first prove the existence and compactness of minimizers, and then, in Section~\ref{Sy5}, the uniqueness of the positive ground state.

\subsection{Existence and compactness of minimizers}

In this subsection we prove Theorem~\ref{thm:main}\textit{(i)}. For $v\in\Hsp$ we write
\begin{align*}
J(v):=\big\|\abs x^{-b}v\big\|_q^q=\int_{\R^N}\abs x^{-bq}\abs v^q\dx .
\end{align*}

For $\theta>0$ and $v\in\Hsp$,
\begin{equation}\label{eq:y13}
\mathcal E(\theta v)=\frac{\theta^2}{2}\,\Da{v}^2
-\frac{\beta\theta^{q}}{q}\big\|\abs x^{-b}v\big\|^q_q ,
\end{equation}
while the mass-preserving scaling $v_t(x)=t^{N/2}v(tx)$, $t>0$, gives
$v_t\in S_\vr$ whenever $v\in S_\vr$ and
\begin{equation}\label{eq:y14}
\mathcal E(v_t)=\frac{t^{2(1+a)}}{2}\,\Da{v}^2
-\frac{\beta\,t^{\sigma}}{q}\big\|\abs x^{-b}v\big\|^q_q,
\qquad \sigma=\frac{N(q-2)}{2}+bq ,
\end{equation}
and $\sigma<2(1+a)$ if and only if $q<\qflat$.

\begin{lemma}\label{lemz10}
Assume \eqref{eq:hyp}. There exists $C=C(N,a,b,q)$ such that, for every $\bar\vr>0$ and every $v\in\Hsp$ with
$\norm v_2\le\bar\vr$,
\begin{equation}\label{eq:coercive}
\mathcal E(v)\ge\frac12\,\Da{v}^2
-\frac{\beta C}{q}\,\bar\vr^{\,(1-\de_q)q}\,\Da{v}^{\de_qq}.
\end{equation}
Consequently:
\begin{itemize}
\item[(i)] $m(\vr)>-\infty$ for every $\vr>0$, with a lower
bound uniform for $\vr$ in compact subsets of $(0,\infty)$;
\item[(ii)] every sequence $(v_n)\subset\Hsp$ with
$\sup_n\norm{v_n}_2<\infty$ and $\sup_n\mathcal E(v_n)<\infty$ is bounded
in $\Hsp$;
\item[(iii)] $m(\vr)<0$ for every $\vr>0$;
\item[(iv)] $\mathcal E(\theta v)<\theta^2\mathcal E(v)$ for every $v\in\Hsp\setminus\{0\}$ and every $\theta>1$;
\item[(v)] there is no $v\in\Hsp$ with $0<\norm v_2<\vr$ and $\mathcal E(v)\le m(\vr)$.
\end{itemize}
\end{lemma}

\begin{proof}Using the inequality \eqref{c1} in \eqref{eq:energy}, we obtain \eqref{eq:coercive}. Since
$\de_qq<2$, the function $$t\mapsto\frac12t^2-Kt^{\de_qq}$$ is bounded below
on $[0,\infty)$ and tends to $+\infty$ as $t\ra\infty$, with both
properties uniform for bounded $K$. Thus, \textit{(i)} and \textit{(ii)} follow.

For \textit{(iii)}, let $v\in S_\vr$. Then $v_t\in S_\vr$ for every $t>0$. By \eqref{eq:y14} and $\sigma<2(1+a)$, the negative term dominates as $t\ra0^+$. Hence $\mathcal E(v_t)<0$ for $t$ small, and $m(\vr)<0$. For \textit{(iv)}, \eqref{eq:y13} gives
\begin{align*}
\mathcal E(\theta v)=\theta^2\mathcal E(v)+\frac\beta q\big(\theta^2-\theta^q\big)\big\|\abs x^{-b}v\big\|_q^q,
\end{align*}
and the last term is negative because $q>2$, $\theta>1$ and $v\neq0$. For \textit{(v)}, assume that such a $v$ exists. Then $\theta:=\vr/\norm v_2>1$ and $\theta v\in S_\vr$. By \textit{(iv)} and \textit{(iii)},
\[
\mathcal E(\theta v)<\theta^2\mathcal E(v)\le\theta^2m(\vr)<m(\vr),
\]
which is impossible.\qed
\end{proof}
\begin{lemma}\label{lemz11}
Let $2<q\le 2^\sharp$. Then $\mathcal E\in C^1(\Hsp,\R)$, with
\begin{align*}
\mathcal E'(v)h=\mathrm{Re}\!\int_{\R^N}\abs x^{-2a}\nabla v\cdot
\overline{\nabla h}\dx
-\beta\,\mathrm{Re}\!\int_{\R^N}\abs x^{-bq}\abs v^{q-2}v\,\bar h\dx ,
\qquad h\in\Hsp .
\end{align*}
Moreover,
$\mathcal E_{\mathcal{L}}\in C^1(H^{1}_{\mathcal{L}})$ with $\mathcal E_{\mathcal{L}}'(u)=\mathcal{L}u-\tilde g(u)$ in
$(H^{1}_{\mathcal{L}})^*$.
\end{lemma}

\begin{proof}The quadratic part is smooth. For $J$, write
$d\nu=\abs x^{-bq}\dx$ and note that $\norm v_{L^q(d\nu)}\le C\norm v_\Hsp$ by
\eqref{c1}. G\^ateaux differentiability of $J$ with
\[
J'(v)h=q\,\mathrm{Re}\int\abs v^{q-2}v\bar h\,d\nu
\]
follows from dominated
convergence: the difference quotients are dominated by
\[
q(\abs v+\abs h)^{q-1}\abs h\in L^1(d\nu)
\]
(H\"older in $L^q(d\nu)$).
For the continuity of $J'$, the pointwise inequality \eqref{eq:y35}, valid for every $q>2$, and H\"older's inequality in
$L^q(d\nu)$ with exponents $\left(\frac q{q-2},q,q\right)$ give
\begin{align*}
\abs{J'(v)h-J'(w)h}
\le q(q-1)\big(\norm v_{L^q(d\nu)}^{q-2}+\norm w_{L^q(d\nu)}^{q-2}\big)
\norm{v-w}_{L^q(d\nu)}\norm h_{L^q(d\nu)} ,
\end{align*}
so $J'$ is Lipschitz on bounded sets of $\Hsp$ by \eqref{c1}. Since a G\^ateaux
differentiable functional with continuous derivative is of class $C^1$ in the Fr\'echet sense, $\mathcal E\in C^1(\Hsp,\R)$.
No bound on $G''$ is used, so the argument covers $2<q<3$. 

For the second assertion, $\mathcal E_{\mathcal L}=C_0^{-1}\,\mathcal E\circ U^{-1}$ by Lemma~\ref{lemz3}. Since $U^{-1}$ is bounded and linear, $\mathcal E_{\mathcal L}\in C^1(H^1_{\mathcal L})$. Transporting the two integrals in $\mathcal E'(v)h$ by the change of variables of Lemma~\ref{lemz1} gives
\begin{align*}
\mathcal E_{\mathcal L}'(u)h=\mathrm{Re}\int_0^\infty\partial u\,\overline{\partial h}\dmu-\tilde\beta\,\mathrm{Re}\int_0^\infty\rho^{-s_q}\abs u^{q-2}u\,\bar h\dmu,\qquad h\in H^1_{\mathcal L},
\end{align*}
which is the pairing of $\mathcal Lu-\tilde g(u)$ with $h$. \qed
\end{proof}

\begin{lemma}\label{lemz12}
Let $0<a<\frac{N-2}{2}$, $a<b<a+1$ and $2<q<2^\sharp$. If $w_n\rightharpoonup w$ in $\Hsp$, then
\begin{align*}
\int_{\R^N}\abs x^{-bq}\abs{w_n}^q\dx\;\longrightarrow\;
\int_{\R^N}\abs x^{-bq}\abs{w}^q\dx .
\end{align*}
\end{lemma}
\begin{proof}Let $M:=\sup_n\norm{w_n}_{\Hsp}$ and $0<r<1<R$. For $b'\in(a,a+1)$, let $2^\sharp(b')$ be the exponent $2^\sharp$ of Proposition~\ref{propz1} with $b'$ in place of $b$. It is continuous and decreasing in $b'$. So we can choose $b_1\in(a,b)$ and $b_2\in(b,a+1)$ with $q<2^\sharp(b_2)<2^\sharp(b_1)$. By \eqref{c1} for $(a,b_1,q)$ and for $(a,b_2,q)$,
\begin{align*}
\int_{|x|>R}\frac{|w_n|^q}{|x|^{bq}}\dx&\le R^{-(b-b_1)q}\int_{\R^N}\frac{|w_n|^q}{|x|^{b_1q}}\dx\le CM^qR^{-(b-b_1)q},\\
\int_{|x|<r}\frac{|w_n|^q}{|x|^{bq}}\dx&\le CM^q\,r^{(b_2-b)q},
\end{align*}
and the same bounds hold for $w$. On the annulus $A=\{r<|x|<R\}$ the weight $|x|^{-2a}$ is bounded above and below. So $w_n\rightharpoonup w$ in $H^1(A)$. Since $b>a$, we have $q<2^\sharp<\frac{2N}{N-2}$. So the Rellich--Kondrachov theorem gives $w_n\to w$ in $L^q(A)$. Hence the integrals over $A$ converge. We choose first $r$ and $R$, and then $n$ large.\qed
\end{proof}

To show that minimizers are radial, we use the following symmetrization. We write $w^*$ for the Schwarz symmetrization of a nonnegative function $w$ vanishing at infinity.
\begin{lemma}\label{lemz15}
Let $v\in\Hsp\setminus\{0\}$, let $w:=|x|^{-a}|v|$, and set $v^\sharp:=|x|^aw^*$. Then $v^\sharp\in\Hsp_r$, $v^\sharp\ge0$,
\begin{align*}
\norm{v^\sharp}_2\le\norm v_2,\qquad \Da{v^\sharp}\le\Da{|v|}\le\Da v,\qquad J(v^\sharp)\ge J(v),
\end{align*}
and if $\Da{v^\sharp}=\Da{|v|}$, then $|v|=v^\sharp$.
\end{lemma}
\begin{proof}Set $\mu_a:=a(N-2-a)>0$. Several assertions of the lemma follow from our previous work~\cite[Lemma~A.4]{goel2026normalized}. After verifying its hypotheses, we prove the remaining two claims namely, the mass inequality and the characterization of equality.  By \cite[Theorem~6.17]{lieb2001analysis}, $|v|\in H^1_{\rm loc}(\R^N)$ and $\abs{\nabla|v|}\le\abs{\nabla v}$ a.e., so that $|v|\in\Hsp$ and $\Da{|v|}\le\Da v$. By the weighted Hardy inequality, since \(0<a<(N-2)/2\),
\begin{align*}
\int_{\R^N}\frac{|v|^2}{|x|^{2a+2}}\dx\le\frac{4}{(N-2-2a)^2}\Da v^2 .
\end{align*}
Since also $v\in L^2(\R^N)$, splitting the integral at $|x|=1$ gives $\int_{\R^N}|x|^{-2a}|v|^2\dx<\infty$. Hence $w\in L^2(\R^N)$, and $|v|$ belongs to the space $Y=D^{1,2}_a(\R^N)\cap L^2(\R^N;|x|^{-2a})$ of~\cite[Section~2]{goel2026normalized}.

We apply \cite[Lemma~A.4]{goel2026normalized} to $|v|$. The lemma and its proof give three facts. First, $v^\sharp\ge0$ is radial and $|x|^{-a}\nabla v^\sharp\in L^2(\R^N)$. Second, $\Da{v^\sharp}\le\Da{|v|}$ and $J(v^\sharp)\ge J(v)$. Third, the map $u\mapsto|x|^{-a}u$ sends $Y$ onto $H^1(\R^N)$, and
\begin{equation}\label{sym1}
\int_{\R^N}|x|^{-2a}\big|\nabla(|x|^af)\big|^2\dx=\int_{\R^N}|\nabla f|^2\dx-\mu_a\int_{\R^N}\frac{|f|^2}{|x|^2}\dx,\qquad f\in H^1(\R^N).
\end{equation}
The case of equality and the bound on the mass are not in~\cite{goel2026normalized}, because the constraint there is the weighted mass.

For the case of equality, since $|v|=|x|^aw$ and $v^\sharp=|x|^aw^*$, the identity \eqref{sym1} with $f=w$ and with $f=w^*$ gives
\begin{align*}
\Da{|v|}^2=\norm{\nabla w}_2^2-\mu_a\int_{\R^N}\frac{w^2}{|x|^2}\dx,\qquad
\Da{v^\sharp}^2=\norm{\nabla w^*}_2^2-\mu_a\int_{\R^N}\frac{(w^*)^2}{|x|^2}\dx .
\end{align*}
By \cite[Lemma~7.17]{lieb2001analysis}, $\norm{\nabla w^*}_2\le\norm{\nabla w}_2$. By \cite[Theorem~3.4]{lieb2001analysis}, applied with the strictly symmetric decreasing function $|x|^{-2}$ and with $(w^2)^*=(w^*)^2$,
\begin{align*}
\int_{\R^N}\frac{(w^*)^2}{|x|^2}\dx\ge\int_{\R^N}\frac{w^2}{|x|^2}\dx,
\end{align*}
with equality only if $w=w^*$. So, if $\Da{v^\sharp}=\Da{|v|}$, equality holds in both inequalities, and therefore $w=w^*$, that is, $|v|=v^\sharp$.

For the mass, let $B$ be a ball centered at $0$. By \cite[Theorem~3.4]{lieb2001analysis}, $\int_B(w^*)^2\dx\ge\int_Bw^2\dx$, and since $\norm{w^*}_2=\norm w_2$, we obtain
\begin{align*}
\int_{\R^N\setminus B}(w^*)^2\dx\le\int_{\R^N\setminus B}w^2\dx .
\end{align*}
We now write
\[
|x|^{2a}=\int_0^\infty\mathbf 1_{\{|x|^{2a}>\tau\}}\,d\tau.
\]
Each set $\{|x|^{2a}>\tau\}$ is the complement of a ball centered at $0$, so Fubini's theorem and the last inequality give
\begin{align*}
\norm{v^\sharp}_2^2=\int_{\R^N}|x|^{2a}(w^*)^2\dx\le\int_{\R^N}|x|^{2a}w^2\dx=\norm v_2^2 .
\end{align*}
Hence $v^\sharp\in L^2(\R^N)$, and $v^\sharp\in\Hsp_r$ by the first of the three facts above.\qed
\end{proof}
\begin{lemma}\label{lemz16}
Assume \eqref{eq:hyp}, let $\vr>0$ and let $v\in\mathcal M_\vr$. Then there exists $\la>0$ such that $v$ is a weak solution of
\begin{align*}
-L_a v+\la v=\beta\abs x^{-bq}\abs v^{q-2}v\qquad\text{in }\Hsp^* .
\end{align*}
Moreover,
\begin{align}\label{eq:y17}
\Da v^2=\frac{2\sigma\,m(\vr)}{\sigma-2(1+a)},\qquad \beta J(v)=\frac{q(1+a)}{\sigma}\Da v^2,\notag\\
\la=\frac{q(1+a)-\sigma}{\sigma\vr^2}\Da v^2 .
\end{align}
In particular $\Da v$, $J(v)$ and $\la$ depend only on $\vr$.
\end{lemma}
\begin{proof}By Lemma~\ref{lemz11} and the Lagrange multiplier rule on the sphere $S_\vr$, there exists $\la\in\R$ such that $\mathcal E'(v)+\la v=0$ in $\Hsp^*$. So $v$ is a weak solution of the equation.  Testing it with $v$ gives
\begin{align}\label{eq:y18}
\Da v^2+\la\vr^2=\beta J(v) .
\end{align}

Since $v_t=t^{N/2}v(t\cdot)\in S_\vr$ for every $t>0$ and $v$ minimizes $\mathcal E$ on $S_\vr$, the function $t\mapsto\mathcal E(v_t)$ has a minimum at $t=1$. By \eqref{eq:y14},
\begin{align*}
0=\frac{d}{dt}\mathcal E(v_t)\Big|_{t=1}&=(1+a)\Da v^2-\frac{\beta\sigma}{q}J(v),
\end{align*}
that is,
\begin{align}
\beta J(v)&=\frac{q(1+a)}{\sigma}\Da v^2 .\label{eq:y19}
\end{align}
Inserting \eqref{eq:y19} into $\mathcal E(v)=m(\vr)$ gives
\begin{align*}
m(\vr)=\frac12\Da v^2-\frac{1+a}{\sigma}\Da v^2=\frac{\sigma-2(1+a)}{2\sigma}\Da v^2 ,
\end{align*}
which is the first identity in \eqref{eq:y17}. The third follows from \eqref{eq:y18} and \eqref{eq:y19}. Finally, $\frac{q(1+a)}{\sigma}>\frac q2>1$ by $\sigma<2(1+a)$. Moreover, $\Da v>0$ because $m(\vr)<0$ by Lemma~\ref{lemz10}\textit{(iii)}. Hence $\la>0$.\qed
\end{proof}

\begin{lemma}\label{lemz17}
Assume \eqref{eq:hyp}, let $\vr>0$ and let $v\in\mathcal M_\vr$. Then $\abs v\in\mathcal M_\vr$, $\abs v$ is radial, continuous and positive on $\R^N\setminus\{0\}$, and $v=e^{i\theta_0}\abs v$ for some $\theta_0\in\R$.
\end{lemma}
\begin{proof}We organize the proof into three steps.

\noi\textbf{Step 1: $\abs v$ is a radial minimizer.} As in the proof of Lemma~\ref{lemz15}, $\abs v\in\Hsp$ and $\Da{\abs v}\le\Da v$. Since $\norm{\abs v}_2=\norm v_2=\vr$ and $J(\abs v)=J(v)$, we have $\abs v\in S_\vr$ and $\mathcal E(\abs v)\le\mathcal E(v)=m(\vr)$. Therefore $\abs v\in\mathcal M_\vr$, and
\begin{align*}
\Da{\abs v}=\Da v .
\end{align*}
Now let $v^\sharp\ne0$ be the function of Lemma~\ref{lemz15} for $\abs v$. Then $\norm{v^\sharp}_2\le\vr$ and $\mathcal E(v^\sharp)\le\mathcal E(\abs v)=m(\vr)$ by Lemma~\ref{lemz15}. So $\norm{v^\sharp}_2=\vr$ by Lemma~\ref{lemz10}\textit{(v)}. Hence $v^\sharp\in S_\vr$ and $\mathcal E(v^\sharp)\ge m(\vr)=\mathcal E(\abs v)$. As $\Da{v^\sharp}\le\Da{\abs v}$ and $J(v^\sharp)\ge J(\abs v)$, this forces $\Da{v^\sharp}=\Da{\abs v}$. Then Lemma~\ref{lemz15} gives $\abs v=v^\sharp$. So $\abs v$ is radial.

\noi\textbf{Step 2: strict positivity of $\abs v$.} Set $\Omega:=\R^N\setminus\{0\}$, which is connected. By Lemma~\ref{lemz16} applied to the minimizer $\abs v$, the function $\abs v$ is a weak solution of
\begin{align*}
-L_a\abs v+\la(\vr)\abs v=\beta\abs x^{-bq}\abs v^{q-1}\qquad\text{in }\Hsp^* .
\end{align*}
In particular, for every $\varphi\in C_c^\infty(\Omega)$ with $\varphi\ge0$,
\begin{align*}
\int_{\R^N}\abs x^{-2a}\nabla\abs v\cdot\nabla\varphi\dx+\la(\vr)\int_{\R^N}\abs v\,\varphi\dx=\beta\int_{\R^N}\abs x^{-bq}\abs v^{q-1}\varphi\dx\ge0 .
\end{align*}
Thus $\abs v\ge0$ is a weak supersolution of the linear equation
\[
\operatorname{div}\big(\abs x^{-2a}\nabla w\big)-\la(\vr)w=0
\]
in $\Omega$. Let $B_{4R}(x_0)$ be a ball with $\overline{B_{4R}(x_0)}\subset\Omega$. On it, the coefficient $\abs x^{-2a}$ is smooth and bounded above and below by positive constants. The weak Harnack inequality \cite[Theorem~8.18]{gilbarg2001elliptic}, with exponent $1<\frac N{N-2}$, gives
\begin{align*}
R^{-N}\int_{B_{2R}(x_0)}\abs v\dx\le C\,\operatorname*{ess\,inf}_{B_R(x_0)}\abs v .
\end{align*}
Let $A$ be the set of $x_0\in\Omega$ such that $\abs v=0$ a.e.\ in a neighbourhood of $x_0$. The set $A$ is open. It is also closed in $\Omega$. Indeed, let $x_n\in A$ with $x_n\to x_0\in\Omega$, and choose $R$ with $\overline{B_{4R}(x_0)}\subset\Omega$. For $n$ large, $\abs v$ vanishes on a set of positive measure inside $B_R(x_0)$. So the right-hand side of the weak Harnack inequality is zero. Hence $\abs v=0$ a.e.\ in $B_{2R}(x_0)$, and $x_0\in A$. Since $\Omega$ is connected and $\abs v\not\equiv0$, it follows that $A=\emptyset$. We apply the inequality once more. It gives $\operatorname{ess\,inf}_{B_R(x_0)}\abs v>0$ for every such ball. Covering by finitely many balls, we get
\begin{align*}
\operatorname*{ess\,inf}_K\abs v>0\qquad\text{for every compact }K\subset\Omega .
\end{align*}
Moreover, the profile of the radial function $\abs v$ belongs to $H^1_{\rm loc}(0,\infty)\subset C(0,\infty)$, so $\abs v$ is continuous on $\Omega$, and therefore $\abs v>0$ on $\Omega$.

\noi\textbf{Step 3: $v$ has constant phase.} Let $\Omega'$ be open with $\overline{\Omega'}\subset\Omega$ compact, and let $c_{\Omega'}:=\min_{\overline{\Omega'}}\abs v>0$ by Step~2. Since $t\mapsto1/t$ is Lipschitz on $[c_{\Omega'},\infty)$, we have $1/\abs v\in H^1(\Omega')\cap L^\infty(\Omega')$ with $\nabla(1/\abs v)=-\nabla\abs v/\abs v^2$. Setting $w:=v/\abs{v}$, we have $\abs{w}=1$, and the product rule yields $w\in W^{1,1}(\Omega')$ with 
\begin{align*}
\nabla v=w\,\nabla\abs v+\abs v\,\nabla w\qquad\text{a.e. in }\Omega' .
\end{align*}
Differentiating $\abs w^2=1$, we obtain
\[
0=\nabla\abs w^2=2\,\mathrm{Re}\big(\bar w\,\nabla w\big).
\]
 As $\nabla\abs v$ is real, it follows that
\begin{align*}
\abs{\nabla v}^2=\abs{\nabla\abs v}^2+\abs v^2\abs{\nabla w}^2+2\abs v\,\nabla\abs v\cdot\mathrm{Re}\big(\bar w\,\nabla w\big)=\abs{\nabla\abs v}^2+\abs v^2\abs{\nabla w}^2
\end{align*}
a.e.\ in $\Omega'$, hence a.e.\ in $\R^N$ ($\Omega'$ is arbitrary and $\{0\}$ is a null set). Multiplying by $\abs x^{-2a}$ and integrating,
\begin{align*}
\Da v^2=\Da{\abs v}^2+\int_{\R^N}\abs x^{-2a}\abs v^2\abs{\nabla w}^2\dx .
\end{align*}
By Step~1 the last integral vanishes. By Step~2, $\abs x^{-2a}\abs v^2>0$ on $\Omega$. So $\nabla w=0$ a.e.\ in $\Omega$. As $\Omega$ is connected and $w\in W^{1,1}_{\rm loc}(\Omega)$, $w$ is a.e.\ equal to a constant $e^{i\theta_0}$. Therefore $v=e^{i\theta_0}\abs v$.\qed
\end{proof}

\noi\textbf{Proof of Theorem~\ref{thm:main}\textit{(i)}.} By Lemma~\ref{lemz10}\textit{(i)} and \textit{(iii)}, $-\infty<m(\vr)<0$. Let $(v_n)\subset S_\vr$ be any minimizing sequence. By Lemma~\ref{lemz10}\textit{(ii)} it is bounded in the Hilbert space $\Hsp$, so, up to a subsequence, $v_n\rightharpoonup v$ in $\Hsp$, and by Lemma~\ref{lemz12},
\begin{align*}
J(v_n)\;\ra\;J(v) .
\end{align*}
If $v=0$, then $J(v_n)\ra0$ and
\[
\mathcal E(v_n)\ge-\frac\beta qJ(v_n)\rightarrow 0,
\]
which contradicts $\mathcal E(v_n)\ra m(\vr)<0$. Hence $v\ne0$, and by weak lower semicontinuity of $\norm\cdot_2$ and of $\Da\cdot$,
\begin{equation}\label{eq:y20}
\norm v_2=:\vr'\le\vr,\qquad
\mathcal E(v)\le\liminf_n\mathcal E(v_n)=m(\vr) .
\end{equation}

By \eqref{eq:y20} and Lemma~\ref{lemz10}\textit{(v)}, $\vr'=\vr$, and then $\mathcal E(v)=m(\vr)$ by \eqref{eq:y20}, that is, $v\in\mathcal M_\vr$. As a consequence,
\begin{align*}
\tfrac12\Da{v_n}^2=\mathcal E(v_n)+\tfrac\beta qJ(v_n)
\;\rightarrow\;m(\vr)+\tfrac\beta qJ(v)=\tfrac12\Da{v}^2 .
\end{align*}
Together with $\norm{v_n}_2\ra\norm v_2$ and the weak convergence in $\Hsp$, this gives $v_n\ra v$ strongly in $\Hsp$. Every subsequence of a minimizing sequence is again minimizing. So every minimizing sequence is relatively compact, and all its limit points lie in $\mathcal M_\vr$. In particular, $\mathcal M_\vr\ne\emptyset$. Moreover, $\mathcal M_\vr$ is compact. Indeed, any sequence in $\mathcal M_\vr$ is minimizing, hence relatively compact. Its limit points remain in $\mathcal M_\vr$ by the continuity of the mass and of $\mathcal E$ (Lemma~\ref{lemz11}).

Finally, let $v\in\mathcal M_\vr$. By Lemma~\ref{lemz16}, $v$ solves \eqref{main2} with $\la=\la(\vr)>0$. By Lemma~\ref{lemz17}, $v=e^{i\theta_0}\abs v$, where $\abs v\in\mathcal M_\vr$ is radial and positive on $\R^N\setminus\{0\}$. Thus $e^{-i\theta_0}v$ is a positive radial solution of \eqref{main2} with multiplier $\la(\vr)$.\qed

\subsection{Uniqueness and nondegeneracy of the positive ground state}\label{Sy5}

In this subsection, we prove Theorem~\ref{thm:unique}. Proposition~\ref{propz7} below also gives the uniqueness and nondegeneracy in Theorem~\ref{thm:wide}\textit{(i)}, which is proved in Section~\ref{Sy8}. We use the theory of Shioji and Watanabe~\cite{shioji2016uniqueness}. It gives uniqueness and nondegeneracy of positive solutions of ordinary differential equations of the form
\begin{align}\label{eq:y22}
u''+\frac{f'}{f}u'-g\,u+h\,u^{q-1}=0\qquad\text{on }(0,\infty)
\end{align}
for a class of coefficients $f$, $g$ and $h$. Throughout this subsection we write
\begin{align*}
\ell:=N-1-2a>1,\qquad \varpi:=2a-bq<0,
\end{align*}
where $\ell>1$ is the condition $a<\frac{N-2}{2}$, and $\varpi<0$ because $b>a$ and $q>2$.

For a radial function $v(x)=u(r)$, $r=\abs x$, we have $L_av=r^{-2a}\big(u''+\frac{\ell}{r}u'\big)$. Hence $v$ solves $-L_av+\la v=\beta\abs x^{-bq}v^{q-1}$ if and only if $u$ solves \eqref{eq:y22} in the variable $r$ with
\begin{align}\label{eq:y22r}
f(r)=r^{\ell},\qquad g(r)=\la r^{2a},\qquad h(r)=\beta r^{\varpi}.
\end{align}
The hypotheses of \cite{shioji2016uniqueness} are not invariant under changes of the radial variable. Only one of them depends on the variable in an essential way. It is the regularity condition (B1)\textit{(iii)} at the origin. In the variable $r$ it requires $bq<1+2a$, and in the variable $\rho$ of Section~\ref{Sy1} it requires $bq<1+a$, that is, $s_q<1$. These restrictions come only from (B1)\textit{(iii)}, and not from the structure of the equation. Indeed, the Pohozaev-type condition (B5) holds in both variables. We therefore use an intermediate variable. For $k>0$ we set $\xi:=r^k$, so that
\begin{align}\label{eq:y22t}
u_r=k\,r^{k-1}u_\xi,\qquad u_{rr}+\frac{\ell}{r}u_r=k^2r^{2k-2}\Big(u_{\xi\xi}+\frac{\ell_k}{\xi}\,u_\xi\Big),\qquad \ell_k:=\frac{\ell-1}{k}+1 .
\end{align}
Dividing \eqref{eq:y22} by $k^2r^{2k-2}$, we see that $u$ solves \eqref{eq:y22} in the variable $r$ with the coefficients \eqref{eq:y22r} if and only if it solves \eqref{eq:y22} in the variable $\xi$ with
\begin{align}\label{eq:y22k}
f(\xi)=\xi^{\ell_k},\qquad g(\xi)=\la_k \xi^{e_k},\qquad h(\xi)=\beta_k \xi^{\varpi_k},
\end{align}
where
\begin{align}\label{eq:y22e}
e_k:=\frac{2+2a}{k}-2,\qquad \varpi_k:=\frac{2+2a-bq}{k}-2,\qquad \la_k:=\frac{\la}{k^2},\qquad \beta_k:=\frac{\beta}{k^2}.
\end{align}
Indeed, $r^{2a+2-2k}=\xi^{e_k}$ and $r^{\varpi+2-2k}=\xi^{\varpi_k}$. For $k=1$ we recover \eqref{eq:y22r}. We fix $k$ such that
\begin{align}\label{eq:y22kk}
\max\{k_0,0\}<k<2+2a-bq,\qquad\text{where}\qquad k_0:=\frac{4(1+a)-2bq-2q(N-2-2a)}{q+2}.
\end{align}
This is possible, because
\begin{align*}
(q+2)(2+2a-bq)-(q+2)k_0=q\,(2N-2-2a-bq)>0
\end{align*}
by \eqref{eq:y27} below. The upper bound on $k$ gives condition (B1)\textit{(iii)} of~\cite{shioji2016uniqueness}, and the lower bound gives condition (B2). Consider $k=a+1$, that is, the variable $\xi=(a+1)\rho$. Then $e_k=0$, $\ell_k=D-1$ and $\varpi_k=-s_q$. Every step below holds in this variable, except (B1)\textit{(iii)} when $s_q\ge1$. Indeed, only (B1)\textit{(iii)} uses the upper bound in \eqref{eq:y22kk}, and $k_0<1<a+1$ by \eqref{eq:y28}. From now on, $f$, $g$ and $h$ are the functions \eqref{eq:y22k} of the variable $\xi$, and $'$ denotes $\frac{d}{d\xi}$.

Following \cite[Section~3]{shioji2016uniqueness}, a \emph{positive solution} of \eqref{eq:y22} is a function $u\in C([0,\infty))\cap C^2((0,\infty))$ with $u>0$ on $[0,\infty)$. It solves \eqref{eq:y22} on $(0,\infty)$ and satisfies $u(\xi)\to0$ as $\xi\to\infty$. We use the auxiliary functions of \cite[Proposition~1]{shioji2016uniqueness},
\begin{align}\label{eq:y23}
\mathfrak{a}=f^{\frac{2q}{q+2}}h^{-\frac{2}{q+2}},\qquad \mathfrak{b}=-\tfrac12\mathfrak{a}'+\frac{f'}{f}\mathfrak{a},\qquad \mathfrak{c}=-\mathfrak{b}'+\frac{f'}{f}\mathfrak{b},\qquad \mathfrak{G}=\mathfrak{b}\,g+\tfrac12\mathfrak{c}'-\tfrac12(\mathfrak{a} g)',
\end{align}
and
\begin{align*}
\mathfrak{J}(\xi;u)=\tfrac12\mathfrak{a}\,u'^2+\mathfrak{b}\,u'u+\tfrac12\mathfrak{c}\,u^2-\tfrac12\mathfrak{a} g\,u^2+\tfrac1{q}\mathfrak{a} h\,u^{q}.
\end{align*}

Let $X$ and $Y$ be the completions, with respect to
\begin{align*}
\norm{\varphi}_X^2=\int_0^\infty\big(\varphi'^2+g\varphi^2\big)f\,d\xi\qquad\text{and}\qquad\norm{\varphi}_Y^{q}=\int_0^\infty h\abs\varphi^{q}f\,d\xi,
\end{align*}
of the smooth compactly supported functions on $[0,\infty)$ whose odd derivatives vanish at $0$ (this class is denoted by $\mathcal T$), and let $I(u)=\frac12\norm u_X^2-\frac1{q}\norm u_Y^{q}$ on $X$. These are the spaces and the functional of \cite[Section~3]{shioji2016uniqueness}, where $Y$ and $\mathcal T$ are denoted by $L$ and $\mathcal D$. We verify the hypotheses (B1)--(B8), (B9$'$) and (B10) of \cite[Section~3]{shioji2016uniqueness}. Then we apply Theorems~1--3 there. We list these hypotheses in our setting, where the interval is $(0,\infty)$.
\begin{itemize}
\item[(B1)]\begin{itemize}\item[\textit{(i)}] $g\in C^1((0,\infty))$, $f,h\in C^3((0,\infty))$, and $f,h>0$.
\item[\textit{(ii)}] $\displaystyle\lim_{\xi\to0}f(\xi)<\infty$.
\item[\textit{(iii)}]
\(\displaystyle\lim_{\xi\to0}\frac1{f(\xi)}\int_0^{\xi}f(|g|+h)\,ds=0.
\)
\item[\textit{(iv)}] There is $\bar R>0$ such that $fg,fh\in L^1(0,\bar R)$, $1/f\notin L^1(0,\bar R)$, and
\begin{align*}
s\mapsto f(s)\big(|g(s)|+h(s)\big)\int_s^{\bar R}\frac{d\sigma}{f(\sigma)}\quad\in L^1(0,\bar R).
\end{align*}
\end{itemize}
\item[(B2)] The limits as $\xi\to0$ of $\mathfrak a$ and $|\mathfrak b|$ are finite, and those of $\mathfrak ag$ and $\mathfrak ah$ are $0$.
\item[(B3)] $\lim_{\xi\to0}\mathfrak c(\xi)\in[0,\infty]$.
\item[(B4)] $\min\{\mathfrak G,0\}\not\equiv0$ on $(0,\infty)$.
\item[(B5)] There is $\kappa\in[0,\infty]$ such that $\mathfrak G\ge0$ on $(0,\kappa)$ and $\mathfrak G\le0$ on $(\kappa,\infty)$. (This is the alternative \textit{(i)} of (B5) in \cite{shioji2016uniqueness}.)
\item[(B6)]
\[
\inf_{\varphi\in\mathcal T\setminus\{0\}}\frac{\norm\varphi_X}{\norm\varphi_Y}>0\quad\text{and}\quad
\inf_{\varphi\in\mathcal T\setminus\{0\}}\frac{\norm\varphi_X^2}{\int_0^\infty(\varphi'^2+|g|\varphi^2)f\,d\xi}>0.
\]
\item[(B7)] The embedding $X\hookrightarrow Y$ is compact. (This is the alternative \textit{(i)} of (B7).)
\item[(B8)] There are $\bar p\ge q-1$, $\bar q\in(1,\bar p)$ and $\bar R>0$ such that the inequality (3.3) of \cite{shioji2016uniqueness}, a Sobolev-type inequality on $(0,\bar R)$ with exponent $\bar p+1$, and the integrability condition (3.4) there,
\[
\int_0^{\bar R}(g^-/h)^{\frac{\bar q+1}{\bar q-1}}hf\,d\xi<\infty,
\]
hold.
\item[(B9$'$)] Every positive $u\in X\cap C([0,\infty))\cap C^2((0,\infty))$ that solves \eqref{eq:y22} on $(T_u,\infty)$ for some $T_u>0$ satisfies $\mathfrak J(\xi;u)\to0$ as $\xi\to\infty$.
\item[(B10)] $\mathfrak G\not\equiv0$ on $(0,\infty)$.
\end{itemize}
Under (B1)--(B5), \eqref{eq:y22} has at most one positive solution $u$ with $\mathfrak J(\xi;u)\to0$ as $\xi\to\infty$ \cite[Theorem~1]{shioji2016uniqueness}. Condition (B9$'$) implies the hypothesis (B9) of \cite[Theorem~2]{shioji2016uniqueness}. So, under (B1)--(B8) and (B9$'$), there is a unique positive solution in $X$ \cite[Theorem~2]{shioji2016uniqueness}. With (B10), it is a nondegenerate critical point of $I$ on $X$ \cite[Theorem~3]{shioji2016uniqueness}.

We first prove the exponential decay of positive solutions, from which condition (B9$'$) of \cite{shioji2016uniqueness} follows.
\begin{lemma}\label{lemz21}
Let $\la>0$, let $R_u>0$, and let $u\in C^2((R_u,\infty))$ be positive and solve \eqref{eq:y22} in the variable $r$, with the coefficients \eqref{eq:y22r}, on $(R_u,\infty)$. Assume that there exists $C_S>0$ such that
\begin{align}\label{eq:y24}
u(r)\le C_S\,r^{-\frac{N-2-2a}{2}}\qquad\text{for }r>R_u .
\end{align}
Set $\varsigma:=\sqrt{\la/2}$. Then there exist $C,r_0>0$ such that
\begin{align*}
u(r)+\abs{u'(r)}\le C\,e^{-\varsigma r/2}\qquad\text{for }r\ge r_0 .
\end{align*}
In particular, in the variable $\xi=r^k$, $\mathfrak{J}(\xi;u)\to0$ as $\xi\to\infty$.
\end{lemma}
\begin{proof}In this proof, $'$ denotes $\frac{d}{dr}$. We first remove the first-order term. Set $\psi(r):=r^{\ell/2}u(r)$. Since
\[
u''+\frac{\ell}{r}u'=r^{-\ell/2}\big(\psi''-\frac{\ell}{2}(\frac{\ell}{2}-1)\frac{\psi}{r^2}\big),
\]
the equation becomes
\begin{align*}
\psi''=V\psi,\qquad V(r):=\la r^{2a}-\beta r^{\varpi}u(r)^{q-2}+\frac{\ell}{2}\Big(\frac{\ell}{2}-1\Big)\frac1{r^2}.
\end{align*}
By \eqref{eq:y24}, $u(r)\to0$ as $r\to\infty$ and $0<\psi(r)\le C_S\,r^{1/2}$ for $r>R_u$. As $\varpi<0$, there is $r_0>\max\{R_u,1\}$ such that
\begin{align*}
\varsigma^2\le V(r)\le2\la r^{2a}\qquad\text{for }r\ge r_0 .
\end{align*}

We now show that $\psi$ decreases to $0$. Assume that $\psi'(r_1)>0$ for some $r_1\ge r_0$. Since $\psi''=V\psi>0$ on $[r_1,\infty)$, the derivative $\psi'$ is increasing there, so $\psi(r)\ge\psi(r_1)+\psi'(r_1)(r-r_1)$ for $r\ge r_1$, which contradicts $\psi(r)\le C_Sr^{1/2}$. Hence $\psi'\le0$ on $[r_0,\infty)$. Therefore $\psi$ decreases to a limit $\psi_\infty\ge0$, and $\psi'$ increases to a limit $\psi'_\infty\le0$. If $\psi'_\infty<0$, then $\psi\to-\infty$, which is impossible, so $\psi'_\infty=0$. If $\psi_\infty>0$, then $\psi''\ge\varsigma^2\psi_\infty>0$ on $[r_0,\infty)$ and $\psi'\to+\infty$, which is also impossible, so $\psi_\infty=0$.

Next we prove the exponential decay. On $[r_0,\infty)$,
\begin{align*}
\frac{d}{dr}\big(\psi'^2-\varsigma^2\psi^2\big)=2\psi'\big(V-\varsigma^2\big)\psi\le0,
\end{align*}
and $\psi'^2-\varsigma^2\psi^2\to0$ as $r\to\infty$. Hence $\psi'^2\ge\varsigma^2\psi^2$. As $\psi'\le0$ and $\psi>0$, this gives $\psi'\le-\varsigma\psi$, and so
\begin{align*}
\psi(r)\le\psi(r_0)\,e^{-\varsigma(r-r_0)}\qquad\text{for }r\ge r_0 .
\end{align*}
Integrating $\psi''=V\psi$ on $[r,\infty)$ and using $\psi'(r)\to0$ as $r\to\infty$, we find
\begin{align*}
\abs{\psi'(r)}=\int_r^\infty V\psi\,ds\le2\la\,\psi(r_0)\,e^{\varsigma r_0}\int_r^\infty s^{2a}e^{-\varsigma s}\,ds\le C\,e^{-\varsigma r/2}\qquad\text{for }r\ge r_0 .
\end{align*}
Since
\begin{align*}
u=r^{-\ell/2}\psi,\qquad u'=r^{-\ell/2}\psi'-\frac{\ell}{2}r^{-\ell/2-1}\psi,
\end{align*}
the bound for $u$ and $u'$ follows. The rate is not optimal, because $V(r)\sim\la r^{2a}$, but it is enough here.

Finally, $u_\xi=u_r/(kr^{k-1})$ by \eqref{eq:y22t}, and the functions $\mathfrak{a}$, $\mathfrak{b}$, $\mathfrak{c}$, $\mathfrak{a}g$ and $\mathfrak{a}h$ are powers of $\xi=r^k$ (see Step~1 of the proof of Proposition~\ref{propz7}). So every term of $\mathfrak{J}(\xi;u)$ is bounded by a power of $r$ times $e^{-\varsigma r}$, and $\mathfrak{J}(\xi;u)\to0$.\qed
\end{proof}
\begin{prop}\label{propz7}
Let $0<a<\frac{N-2}{2}$, $a<b<a+1$, $2<q<2^\sharp$ and $\la>0$.
\begin{itemize}
\item[(i)] The problem
\begin{align}\label{eq:y21}
-L_av+\la v=\beta\abs x^{-bq}v^{q-1}\ \ \text{in }\Hsp^*,\qquad v\in\Hsp_r,\qquad v\ge0,\qquad v\not\equiv0,
\end{align}
has at most one solution.
\item[(ii)] If $v$ solves \eqref{eq:y21}, then $v$ is nondegenerate in the radial space: if a real-valued $w\in\Hsp_r$ satisfies
\begin{align*}
\int_{\R^N}\Big(\abs x^{-2a}\nabla w\cdot\nabla\varphi+\la w\varphi-(q-1)\beta\abs x^{-bq}v^{q-2}w\varphi\Big)\dx=0
\end{align*}
for every real-valued $\varphi\in\Hsp_r$, then $w=0$.
\item[(iii)] Assume \eqref{eq:hyp}. For every $\vr>0$, the Lagrange multiplier $\la=\la(\vr)$ is the same for all elements of $\mathcal M_\vr$, there is exactly one positive $Q_\vr\in\mathcal M_\vr$, and
\begin{align*}
\mathcal M_\vr=\big\{e^{i\theta}Q_\vr:\ \theta\in\R\big\}.
\end{align*}
\end{itemize}
\end{prop}
\begin{proof}We divide the proof into four main steps.

\noi\textbf{Step 1: the spaces and the auxiliary functions.} For radial $v(x)=u(\abs x)$, we have $dx=\omega_{N-1}r^{N-1}dr$. In the variable $\xi=r^k$ we have $d\xi=kr^{k-1}dr$, $u_r^2=k^2r^{2k-2}u_\xi^2$ by \eqref{eq:y22t}, and, by \eqref{eq:y22k},
\begin{align*}
f(\xi)=r^{\ell+k-1},\qquad f(\xi)g(\xi)=\frac{\la}{k^2}\,r^{N-k},\qquad f(\xi)h(\xi)=\frac{\beta}{k^2}\,r^{N-k-bq},
\end{align*}
because $k\ell_k=\ell+k-1$, $\ell+k-1+2a+2-2k=N-k$ and $\ell+k-1+\varpi+2-2k=N-k-bq$. Hence
\begin{align*}
\int_0^\infty u_r^2\,r^{N-1-2a}\,dr&=k\int_0^\infty u_\xi^2\,f\,d\xi,\qquad \la\int_0^\infty u^2\,r^{N-1}\,dr=k\int_0^\infty g\,u^2\,f\,d\xi,\\
\beta\int_0^\infty u^{q}\,r^{N-1-bq}\,dr&=k\int_0^\infty h\,u^{q}\,f\,d\xi,
\end{align*}
and therefore
\begin{align*}
\norm u_X^2=\frac1{k\,\omega_{N-1}}\Big(\Da v^2+\la\norm v_2^2\Big),\qquad \norm u_Y^{q}=\frac{\beta}{k\,\omega_{N-1}}\int_{\R^N}\abs x^{-bq}\abs v^q\dx .
\end{align*}
The first norm is equivalent to the norm of $\Hsp$. By \cite[Lemma~9]{shioji2016uniqueness}, the space $X$ is also the completion of $C_c^\infty((0,\infty))$. The proof of that lemma uses only three facts. First, $1/f\notin L^1(0,1)$, because $\ell_k>1$. Second, $fg\in L^1(0,1)$, because $f(\xi)g(\xi)=\la_k\xi^{\frac Nk-1}$. Third, $g\ge0$. It does not use (B6), which is verified in Step~2. The map $r\mapsto r^k$ maps $C_c^\infty((0,\infty))$ onto itself. So Lemmas~\ref{lemz2} and~\ref{lemz3} show that this completion is $\Hsp_r$. Thus $X=\Hsp_r$, restricted to real-valued functions, with equivalent norms. Moreover
\begin{align*}
I(u)=\frac1{k\,\omega_{N-1}}\Big(\mathcal E(v)+\frac\la2\norm v_2^2\Big),
\end{align*}
and, for real-valued $\phi,\psi\in X$ and $v\ge0$,
\begin{align}\label{eq:y25}
I''(u)[\phi,\psi]=\frac1{k\,\omega_{N-1}}\int_{\R^N}\Big(\abs x^{-2a}\nabla\phi\cdot\nabla\psi+\la\phi\psi-(q-1)\beta\abs x^{-bq}v^{q-2}\phi\psi\Big)\dx .
\end{align}
Finally, every $v\in\Hsp_r$ satisfies the decay bound \eqref{eq:y24}. Indeed, by \eqref{eq:y12} with $\mathsf r=2$,
\begin{align*}
\rho^{\frac{D-2}{2}}\abs{(Uv)(\rho)}\le C\norm{\partial(Uv)}_{L^2(d\mu)},\qquad\text{and}\qquad \rho^{\frac{D-2}{2}}=(a+1)^{-\frac{D-2}{2}}\abs x^{\frac{N-2-2a}{2}} .
\end{align*}

We now compute the auxiliary functions. Set
\begin{align*}
\vartheta:=\frac{2(q\ell_k-\varpi_k)}{q+2},\qquad C_{\mathfrak{a}}:=\beta_k^{-\frac2{q+2}},\qquad \mathfrak{b}_0:=\ell_k-\frac\vartheta2,\qquad \mathfrak{c}_0:=\ell_k+1-\vartheta .
\end{align*}
The definitions \eqref{eq:y23} give
\begin{align*}
\mathfrak{a}=C_{\mathfrak{a}}\xi^{\vartheta},\qquad \mathfrak{b}=C_{\mathfrak{a}}\mathfrak{b}_0\,\xi^{\vartheta-1},\qquad \mathfrak{c}=C_{\mathfrak{a}}\mathfrak{b}_0\mathfrak{c}_0\,\xi^{\vartheta-2}.
\end{align*}
Since
\[
(\mathfrak{a}g)'=\la_kC_{\mathfrak{a}}(\vartheta+e_k)\xi^{\vartheta+e_k-1}\qquad\text{and}\qquad \mathfrak{b}_0-\frac{\vartheta+e_k}{2}=\ell_k-\vartheta-\frac{e_k}2,
\]
we obtain
\begin{align}\label{eq:y26}
\mathfrak{G}=C_{\mathfrak{a}}\,\xi^{\vartheta-3}\Big[\la_k\Big(\ell_k-\vartheta-\frac{e_k}2\Big)\xi^{e_k+2}+K\Big],\qquad K:=\tfrac12\mathfrak{b}_0\mathfrak{c}_0(\vartheta-2),\qquad e_k+2=\frac{2+2a}{k}>0 .
\end{align}
We record the signs of the constants. The constants $\mathfrak{b}_0$, $\mathfrak{c}_0$ and $\ell_k-\vartheta-\frac{e_k}2$ are $\frac1k$ times their values for $k=1$. First, by \eqref{eq:y22t} and \eqref{eq:y22e},
\begin{align*}
2\ell_k+\varpi_k=\frac{2\ell+2a-bq}{k}=\frac{2N-2-2a-bq}{k}.
\end{align*}
We have $b\,2^\sharp<2+2a$, because
\begin{align*}
2Nb-(2+2a)(N+2b-2a-2)=(b-a-1)(2N-4-4a)<0 .
\end{align*}
Hence $bq<b\,2^\sharp<2+2a<2N-2-2a$, where the last inequality is $2a<N-2$.  Hence
\begin{align}\label{eq:y27}
\mathfrak{b}_0=\frac{2\ell_k+\varpi_k}{q+2}=\frac{2N-2-2a-bq}{k(q+2)}>0 .
\end{align}
Next, by \eqref{eq:y22t}, \eqref{eq:y22e} and the definition of $k_0$ in \eqref{eq:y22kk},
\begin{align}\label{eq:y28}
\vartheta-1=\frac{2q\ell_k-2\varpi_k-q-2}{q+2}=\frac{2q(N-2-2a)-4(1+a)+2bq+(q+2)k}{k(q+2)}=\frac{k-k_0}{k}>0 .
\end{align}
In particular $k_0<1$, because for $k=1$ the numerator equals $q(2\ell-1)-2\varpi-2>0$. A direct computation gives
\begin{align}\label{eq:y29}
\ell_k-\vartheta-\frac{e_k}2=\frac{(2-q)\ell_k+2\varpi_k-\frac{q+2}2e_k}{q+2}=-\frac{(q-2)(N-1-a)+2bq}{k(q+2)}<0 ,
\end{align}
where the terms without the factor $\frac1k$ cancel, since $(2-q)-4+(q+2)=0$. Next,
\begin{align}\label{eq:y30}
\mathfrak{c}_0=\frac{(2-q)\ell_k+2\varpi_k+q+2}{q+2}=\frac{2N-q(N+2b-2a-2)}{k(q+2)}>0,
\end{align}
because $\mathfrak{c}_0>0$ is equivalent to $q<2^{\sharp}$, which holds by Proposition~\ref{propz4}. Finally,
\begin{equation}\label{eq:y31}
\begin{split}
&\vartheta+\varpi_k=q\,\mathfrak{b}_0>0,\qquad e_k+1>\varpi_k+1=\frac{2+2a-bq}{k}-1>0,\\
&\ell_k+e_k+1=\frac Nk,\qquad \ell_k+\varpi_k+1=\frac{N-bq}{k}>0,
\end{split}
\end{equation}
by \eqref{eq:y27}, by the upper bound in \eqref{eq:y22kk}, and by $bq<2+2a<N$, respectively.

\noi\textbf{Step 2: the hypotheses of \cite{shioji2016uniqueness}.} We first verify (B1)--(B5) and (B10), using the formulas of Step~1. Condition (B1)\textit{(i)} is clear, and (B1)\textit{(ii)} holds because $f(\xi)=\xi^{\ell_k}\to0$ as $\xi\to0$, where $\ell_k>1$ since $\ell>1$. For (B1)\textit{(iii)}, \eqref{eq:y31} gives
\begin{align*}
\frac1{\xi^{\ell_k}}\int_0^\xi s^{\ell_k}\big(\la_ks^{e_k}+\beta_ks^{\varpi_k}\big)\,ds=\frac{k\la_k\,\xi^{e_k+1}}{N}+\frac{k\beta_k\,\xi^{\varpi_k+1}}{N-bq}\longrightarrow0\qquad(\xi\to0),
\end{align*}
because $e_k+1>0$ and $\varpi_k+1>0$. This is the only place where the upper bound in \eqref{eq:y22kk} is used. For (B1)\textit{(iv)}, we take $\bar R=1$. Then $fg=\la_k\xi^{\frac Nk-1}$ and $fh=\beta_k\xi^{\frac{N-bq}k-1}$ are integrable on $(0,1)$ by \eqref{eq:y31}, and $1/f=\xi^{-\ell_k}\notin L^1(0,1)$ because $\ell_k>1$. Moreover, since $\ell_k>1$,
\begin{align*}
\int_\xi^1 s^{-\ell_k}\,ds\le\frac{\xi^{1-\ell_k}}{\ell_k-1},\qquad\text{so that}\qquad f(\xi)\big(g(\xi)+h(\xi)\big)\int_\xi^1\frac{ds}{f(s)}\le\frac{\la_k\xi^{e_k+1}+\beta_k\xi^{\varpi_k+1}}{\ell_k-1},
\end{align*}
and the right-hand side is integrable on $(0,1)$ by \eqref{eq:y31}.

For (B2), we have, as $\xi\to0$,
\begin{align*}
\mathfrak{a}=C_{\mathfrak{a}}\xi^\vartheta\to0,\qquad \abs{\mathfrak{b}}=C_{\mathfrak{a}}\mathfrak{b}_0\xi^{\vartheta-1}\to0,\qquad \mathfrak{a}g=\la_kC_{\mathfrak{a}}\xi^{\vartheta+e_k}\to0,\qquad \mathfrak{a}h=\beta_kC_{\mathfrak{a}}\xi^{\vartheta+\varpi_k}\to0,
\end{align*}
by \eqref{eq:y28} for the first two limits and by \eqref{eq:y31} for the last two. The limit of $\abs{\mathfrak b}$ is the only place where the lower bound in \eqref{eq:y22kk} is used. For (B3), the coefficient $C_{\mathfrak{a}}\mathfrak{b}_0\mathfrak{c}_0$ of $\mathfrak{c}$ is positive by \eqref{eq:y27} and \eqref{eq:y30}. Hence $\lim_{\xi\to0}\mathfrak{c}(\xi)$ equals $0$, a positive number, or $+\infty$, according as $\vartheta>2$, $\vartheta=2$ or $\vartheta<2$.

For (B4), (B5) and (B10), we use the bracket in \eqref{eq:y26}. By \eqref{eq:y29} and $e_k+2>0$, it is a strictly decreasing function of $\xi$, and it tends to $-\infty$ as $\xi\to\infty$. If $K\le0$, then $\mathfrak{G}<0$ on $(0,\infty)$, and (B5) holds with $\kappa=0$. If $K>0$, the bracket vanishes exactly at
\begin{align*}
\kappa=\Big(\frac{K}{\la_k(\vartheta+\frac{e_k}2-\ell_k)}\Big)^{\frac1{e_k+2}},
\end{align*}
so that $\mathfrak{G}>0$ on $(0,\kappa)$ and $\mathfrak{G}<0$ on $(\kappa,\infty)$. In both cases $\mathfrak{G}<0$ for large $\xi$, which proves (B4) and (B10).

We now verify (B6)--(B9$'$). Let $\varphi\in\mathcal T$ and $v(x):=\varphi(\abs x^k)$. The identities at the beginning of Step~1 show that $\Da v$ and $\norm v_2$ are finite, so $v\in\Hsp_r$, and \eqref{c1} gives
\begin{align*}
\norm\varphi_Y^{q}=\frac{\beta}{k\,\omega_{N-1}}\big\|\abs x^{-b}v\big\|_q^q\le C\,\Da v^{\de_qq}\norm v_2^{(1-\de_q)q}\le C\norm\varphi_X^{q}.
\end{align*}
This is the first part of (B6). The second part holds with infimum $1$, because $g\ge0$. In view of Step~1, condition (B7) is Lemma~\ref{lemz12}. For (B8), inequality (3.3) of \cite{shioji2016uniqueness} holds with $\bar p=q-1$ by \cite[Remark~8]{shioji2016uniqueness}, and condition (3.4) holds for any $\bar q\in(1,q-1)$ because $g^-\equiv0$, see \cite[Remark~9\textit{(i)}]{shioji2016uniqueness}. Finally, (B9$'$) follows from Lemma~\ref{lemz21}. Indeed, every $u\in X=\Hsp_r$ satisfies \eqref{eq:y24} by Step~1, and a solution of \eqref{eq:y22} in the variable $\xi$ on $(T_u,\infty)$ solves it in the variable $r$, with the coefficients \eqref{eq:y22r}, on $(T_u^{1/k},\infty)$.

\noi\textbf{Step 3: every solution of \eqref{eq:y21} is a positive solution of \eqref{eq:y22}.} Let $v$ solve \eqref{eq:y21} and write $v(x)=u(\abs x)$. We show that, in the variable $\xi$,
\begin{align*}
u\in C([0,\infty))\cap C^2((0,\infty)),\qquad u>0\ \text{on }[0,\infty),\qquad u(\xi)\to0\ \text{as }\xi\to\infty,
\end{align*}
and that $u$ solves \eqref{eq:y22}. We first show that $u$ is a classical solution of \eqref{eq:y22} and is positive on $(0,\infty)$. Testing \eqref{eq:y21} with $\varphi(x)=\eta(\abs x)$, $\eta\in C_c^\infty((0,\infty))$, we obtain, in the variable $r$ and with the coefficients \eqref{eq:y22r},
\begin{align*}
\big(fu'\big)'=f\big(gu-hu^{q-1}\big)\qquad\text{in }\mathcal D'((0,\infty)).
\end{align*}
Since $u\in H^1_{\rm loc}((0,\infty))\subset C((0,\infty))$, the right-hand side is continuous. Hence $fu'\in C^1((0,\infty))$, and $u\in C^2((0,\infty))$ solves \eqref{eq:y22} classically. As $r\mapsto r^k$ is a diffeomorphism of $(0,\infty)$, the same holds in the variable $\xi$, with the coefficients \eqref{eq:y22k}.

Now suppose that $u(\xi_1)=0$ for some $\xi_1>0$. Then $u'(\xi_1)=0$, because $u\ge0$ has a minimum at $\xi_1$. Since $q>2$, the function $z\mapsto-gz+hz^{q-1}$ is locally Lipschitz on $[0,\infty)$, so uniqueness for the Cauchy problem at $\xi_1$ gives $u\equiv0$, which is excluded. Thus, $u>0$ on $(0,\infty)$.

Next, we show that $u$ extends continuously to $[0,\infty)$ with $u(0)>0$. Since \eqref{eq:y21} holds for every real-valued radial test function in $\Hsp_r=X$, the function $u$ is a nonnegative critical point of $I$ in $X$. Then \cite[Proposition~6]{shioji2016uniqueness}, which applies to nonnegative critical points of $I$ as in the proof of \cite[Theorem~2]{shioji2016uniqueness}, and \cite[Lemma~1]{shioji2016uniqueness} give
\begin{align*}
\sup_{0<\xi<1}u(\xi)<\infty,\qquad \lim_{\xi\to0}u'(\xi)=0 .
\end{align*}
In particular, $u$ is Lipschitz near $0$ in the variable $\xi$ and extends continuously to $[0,\infty)$. If $u(0)=0$, then \cite[Lemma~2]{shioji2016uniqueness}, applied to $u$ and to the zero function, gives $u\equiv0$, which is excluded. Hence $u(0)>0$.

Finally, $u(\xi)\to0$ as $\xi\to\infty$ by \eqref{eq:y24}. Thus $u$ is a positive solution of \eqref{eq:y22}, and $\mathfrak{J}(\xi;u)\to0$ as $\xi\to\infty$ by Lemma~\ref{lemz21}.

\noi\textbf{Step 4: proof of \textit{(i)}--\textit{(iii)}.} Let $v_1$ and $v_2$ solve \eqref{eq:y21}. By Step~3, their profiles are positive solutions of \eqref{eq:y22} with $\mathfrak J(\xi;\cdot)\to0$ as $\xi\to\infty$. Since (B1)--(B5) hold by Step~2, \cite[Theorem~1]{shioji2016uniqueness} shows that the two profiles coincide. This proves \textit{(i)}.

For \textit{(ii)}, let $v$ solve \eqref{eq:y21}, with profile $u$. By Step~2, conditions (B1)--(B8) and (B9$'$) hold, so \cite[Theorem~2]{shioji2016uniqueness} gives a unique positive solution $\bar u\in X$ of \eqref{eq:y22}. By Step~3, $u$ is also a positive solution with $\mathfrak J(\xi;u)\to0$, and \cite[Theorem~1]{shioji2016uniqueness} gives $u=\bar u$. Since (B10) also holds, \cite[Theorem~3]{shioji2016uniqueness} shows that $\bar u$ is a nondegenerate critical point of $I$, that is,
\begin{align*}
I''(\bar u)[\phi,\psi]=0\quad\text{for every }\psi\in X\qquad\Longrightarrow\qquad\phi=0 .
\end{align*}
By \eqref{eq:y25}, this is the assertion of \textit{(ii)}.

For \textit{(iii)}, Lemma~\ref{lemz16} shows that all elements of $\mathcal M_\vr$ have the same Lagrange multiplier $\la(\vr)>0$. Let $v_1,v_2\in\mathcal M_\vr$. By Lemma~\ref{lemz17}, there are $\theta_1,\theta_2\in\R$ such that
\begin{align*}
v_j=e^{i\theta_j}\abs{v_j},\qquad \abs{v_j}\in\mathcal M_\vr,\qquad \abs{v_j}>0\ \text{on }\R^N\setminus\{0\},\qquad j=1,2 .
\end{align*}
By Lemma~\ref{lemz16} applied to $\abs{v_j}$, both $\abs{v_1}$ and $\abs{v_2}$ solve \eqref{eq:y21} with $\la=\la(\vr)$. So $\abs{v_1}=\abs{v_2}$ by \textit{(i)}, and hence $v_1=e^{i(\theta_1-\theta_2)}v_2$. Conversely, $e^{i\theta}v\in\mathcal M_\vr$ for every $v\in\mathcal M_\vr$ and $\theta\in\R$. Setting $Q_\vr:=\abs{v_1}$ proves \textit{(iii)}.\qed
\end{proof}
\begin{lemma}\label{lemz22}
Let $Q$ be a positive solution of \eqref{main2} with frequency $\nu>0$, and for $\la>0$ set
\begin{align*}
Q_\la(x):=\la^{\frac{1}{q-2}\left(1-\frac{bq}{2+2a}\right)}Q\big(\la^{\frac1{2+2a}}x\big).
\end{align*}
Then $Q_\la$ is a positive solution of \eqref{main2} with frequency $\la\nu$, and
\begin{align*}
\norm{Q_\la}_2^2=\la^{\gamma_q}\norm Q_2^2,\qquad \gamma_q:=\frac{(2N+4+4a)-q(N+2b)}{(q-2)(2+2a)}=\frac{(N+2b)(\qflat-q)}{(q-2)(2+2a)} .
\end{align*}
\end{lemma}
\begin{proof}Let $t:=\la^{\frac1{2+2a}}$ and $A:=\la^{\frac{1}{q-2}\left(1-\frac{bq}{2+2a}\right)}$. Since $L_a[Q(t\cdot)](x)=t^{2+2a}(L_aQ)(tx)$, $t^{2+2a}=\la$ and $\abs x^{-bq}=t^{bq}\abs{tx}^{-bq}$,
\begin{align*}
-L_aQ_\la+\la\nu Q_\la-\beta\abs x^{-bq}Q_\la^{q-1}
&=At^{2+2a}\Big(-(L_aQ)(tx)+\nu Q(tx)\\
&\qquad-\beta A^{q-2}t^{bq-2-2a}\abs{tx}^{-bq}Q^{q-1}(tx)\Big),
\end{align*}
and
\[
A^{q-2}t^{bq-2-2a}=\la^{1-\frac{bq}{2+2a}}\la^{\frac{bq-2-2a}{2+2a}}=1,
\]
so the right-hand side vanishes. Moreover
\begin{align*}
\norm{Q_\la}_2^2=A^2t^{-N}\norm Q_2^2,\qquad A^2t^{-N}=\la^{\frac{2(2+2a-bq)}{(q-2)(2+2a)}-\frac{N}{2+2a}}=\la^{\gamma_q}.\qed
\end{align*}
\end{proof}

\noi\textbf{Proof of Theorem~\ref{thm:unique}.} Proposition~\ref{propz7} gives three facts: the single-orbit property, the independence of $\la(\vr)$ from the element of $\mathcal M_\vr$, and the nondegeneracy of $Q_\vr$ (with $\la=\la(\vr)$ in \textit{(ii)}). By Theorem~\ref{thm:main}\textit{(i)}, there is a positive solution of \eqref{main2} with some frequency $\la_0>0$. Lemma~\ref{lemz22} with $\la=1/\la_0$ turns it into a positive solution $Q$ with frequency $1$. This solution is unique by Proposition~\ref{propz7}\textit{(i)}. By Lemma~\ref{lemz22} and Proposition~\ref{propz7}\textit{(i)}, $Q_{\la(\vr)}$ is the unique positive solution with frequency $\la(\vr)$, so $Q_\vr=Q_{\la(\vr)}$ and $\vr^2=\la(\vr)^{\gamma_q}\norm Q_2^2$. Since $\gamma_q>0$ under \eqref{eq:hyp}, the map
\[
\vr\mapsto\la(\vr)=\big(\vr^2/\norm Q_2^2\big)^{1/\gamma_q}
\]
is a strictly increasing bijection of $(0,\infty)$ onto itself.\qed

\section{The evolution problem}\label{Sy6}

In this section we study the evolution equation \eqref{e1}. We prove Theorem~\ref{thm:main}\textit{(ii)}, and then, in Section~\ref{Sy7}, Theorem~\ref{thm:main}\textit{(iii)}. Existence comes from the energy method of~\cite{okazawa2012energy} (Proposition~\ref{propz8}). The uniqueness of weak solutions follows from Strichartz estimates. We use the variable $\rho$ for radial solutions (Proposition~\ref{propz9}) and a metric cone for general ones (Proposition~\ref{propz12}). The local theory does not need $q<\qflat$. It holds under the weaker assumption
\begin{equation}\label{eq:hypLWP}
0<a<\frac{N-2}{2},\qquad a<b<a+1,\qquad 2<q<2^\sharp ,
\end{equation}
and only the global existence uses $q<\qflat$, through Lemma~\ref{lemz10}.

As in Definition~\ref{def:weak}, $\mathcal Y$ denotes $\Hsp$ or $\Hsp_r$. We say that weak solutions of \eqref{e1} in $\mathcal Y$ are \emph{unique} if the following holds. Two weak solutions in $\mathcal Y$ on a bounded interval that coincide at one time coincide on the whole interval.

\subsection{Existence}
The energy method of Cazenave~\cite[Theorem~3.7.1]{cazenave2003semilinear} does not apply directly, because $\Hsp$ does not embed in $L^p(\R^N)$ for any $p>2$. Indeed, let $\varphi\in C_c^\infty(\R^N)\setminus\{0\}$, $|x_R|=R$ and $v_R(x):=R^{aN/2}\varphi\big(R^a(x-x_R)\big)$. Then $\norm{v_R}_{\Hsp}$ stays bounded, while
\[
\norm{v_R}_p^p=R^{aN(p-2)/2}\norm\varphi_p^p\to\infty
\]
as $R\to\infty$. We instead use the abstract method of~\cite{okazawa2012energy}.
\begin{prop}\label{propz8}
Assume \eqref{eq:hypLWP}. For every $M>0$ there is $T_M>0$ such that, for every $u_0\in\mathcal Y$ with $\norm{u_0}_{\Hsp}\le M$, there is a weak solution $u$ of \eqref{e1} in $\mathcal Y$ on $(-T_M,T_M)$ with $u(0)=u_0$. It is weakly continuous from $[-T_M,T_M]$ to $\mathcal Y$, and for $|t|\le T_M$
\begin{equation}\label{eq:y212}
\norm{u(t)}_{\Hsp}\le2M,\qquad\norm{u(t)}_2=\norm{u_0}_2,\qquad\mathcal E(u(t))\le\mathcal E(u_0).
\end{equation}
If weak solutions of \eqref{e1} in $\mathcal Y$ are unique, then $u\in C([-T_M,T_M];\mathcal Y)\cap C^1([-T_M,T_M];\mathcal Y^*)$ and $\mathcal E(u(t))=\mathcal E(u_0)$ for $|t|\le T_M$.
\end{prop}
\begin{proof}We use the abstract theory of~\cite{okazawa2012energy}. Let $S$ be the nonnegative self-adjoint operator in $L^2_{\mathcal Y}$ associated with the closed form $v\mapsto\Da v^2$ on $\mathcal Y$. Then $\mathcal D((1+S)^{1/2})=\mathcal Y$ with the norm of $\Hsp$. The extension of $S$ to $\mathcal Y^*$ is $-L_a$, and \eqref{e1} is
\begin{align*}
i\partial_tu=Su+g(u),\qquad\text{where}\quad g(u):=-\beta|x|^{-bq}|u|^{q-2}u\quad\text{and}\quad\mathcal G(u):=-\frac\beta q\,J(u).
\end{align*}
The weak solutions of Definition~\ref{def:weak} are those of \cite[Definition~2.1]{okazawa2012energy}, and $$\frac12\norm{S^{1/2}u}_2^2+\mathcal G(u)=\mathcal E(u).$$ Okazawa, Suzuki and Yokota~\cite{okazawa2012energy} assume five conditions (G1)--(G5) on $g\colon\mathcal Y\to\mathcal Y^*$, which we state and check below. Under these conditions, \cite[Theorem~2.2]{okazawa2012energy} gives the weak solution of Proposition~\ref{propz8}. It also gives its weak continuity, the conservation of the mass and $\mathcal E(u(t))\le\mathcal E(u_0)$. Then \cite[Theorem~2.3]{okazawa2012energy} gives the last assertion. For the approximate solutions $u_\varepsilon$, \cite[Lemma~4.2]{okazawa2012energy} gives $\norm{u_\varepsilon(t)}_{\Hsp}\le cM$ for $|t|\le T_M$, for any prescribed $c>1$. We take $c=2$, and the bound passes to the weak limit \cite[(4.15)]{okazawa2012energy}.

The conditions are required for all $M>0$ and all $u,v\in\mathcal Y$ with $\norm u_{\Hsp},\norm v_{\Hsp}\le M$. We recall that $\norm{|x|^{-b}w}_q\le C\norm w_{\Hsp}$ for $w\in\Hsp$, by \eqref{c1}.

\noi\textit{(G1) There is $\mathcal G\in C^1(\mathcal Y,\R)$ with $\mathcal G'=g$.} This holds by Lemma~\ref{lemz11}.

\noi\textit{(G2) $\norm{g(u)-g(v)}_{\mathcal Y^*}\le C(M)\norm{u-v}_{\Hsp}$.} We have $g=-\frac\beta qJ'$. So the bound for $J'(v)h-J'(w)h$ in the proof of Lemma~\ref{lemz11} gives
\begin{align*}
\norm{g(u)-g(v)}_{\mathcal Y^*}\le CM^{q-2}\norm{u-v}_{\Hsp}.
\end{align*}

\noi\textit{(G3) For every $\epsilon>0$ there is $C_\epsilon(M)$ such that $|\mathcal G(u)-\mathcal G(v)|\le\epsilon+C_\epsilon(M)\norm{u-v}_2$.} We have
\[
\big||z|^q-|w|^q\big|\le q\,(|z|+|w|)^{q-1}|z-w|
\]
for $z,w\in\mathbb C$. By H\"older's inequality and \eqref{c1},
\begin{align*}
|J(u)-J(v)|&\le q\,\big\||x|^{-b}(|u|+|v|)\big\|_q^{q-1}\,\big\||x|^{-b}(u-v)\big\|_q\\
&\le CM^{q-1}\,\Da{(u-v)}^{\delta_q}\norm{u-v}_2^{1-\delta_q}.
\end{align*}
Here $\Da{(u-v)}\le2M$, and $\delta_q<1$ because $q<2^\sharp$. So (G3) follows from Young's inequality.

\noi\textit{(G4) $\langle g(u),iu\rangle=0$.} Indeed,
\[
\langle g(u),iu\rangle=\mathrm{Re}\big(i\beta J(u)\big)=0.
\]

\noi\textit{(G5) Let $I$ be a bounded open interval, let $(w_n)$ be bounded in $L^\infty(I;\mathcal Y)$, with $w_n(t)\rightharpoonup w(t)$ in $\mathcal Y$ for a.e.\ $t\in I$, and let $g(w_n)\to f$ weakly-$*$ in $L^\infty(I;\mathcal Y^*)$. Then
\begin{align*}
\int_I\langle f,iw\rangle\,dt=\lim_{n\to\infty}\int_I\langle g(w_n),iw_n\rangle\,dt ,
\end{align*}
and $f=g(w)$ if, in addition, $w_n(t)\to w(t)$ in $L^2$ for a.e.\ $t\in I$.} We first show that
\begin{equation}\label{eq:gcont}
u_n\rightharpoonup u\ \text{ in }\Hsp\qquad\Longrightarrow\qquad g(u_n)\to g(u)\ \text{ in }\Hsp^* .
\end{equation}
Set $h_n:=|x|^{-b}u_n$ and $h:=|x|^{-b}u$. The map $w\mapsto|x|^{-b}w$ is linear and bounded from $\Hsp$ to $L^q(\R^N)$. So $h_n\rightharpoonup h$ in $L^q(\R^N)$, and $\norm{h_n}_q\to\norm h_q$ by Lemma~\ref{lemz12}. Hence $h_n\to h$ in $L^q(\R^N)$, because this space is uniformly convex. The map $z\mapsto|z|^{q-2}z$ is continuous from $L^q(\R^N)$ to $L^{\frac q{q-1}}(\R^N)$, and for $\varphi\in\Hsp$
\begin{align*}
\big|\langle g(u_n)-g(u),\varphi\rangle\big|\le\beta\,\big\||h_n|^{q-2}h_n-|h|^{q-2}h\big\|_{\frac q{q-1}}\,\norm{|x|^{-b}\varphi}_q ,
\end{align*}
where $\norm{|x|^{-b}\varphi}_q\le C\norm\varphi_{\Hsp}$. This proves \eqref{eq:gcont}. Now let $(w_n)$, $w$ and $f$ be as in (G5), and let $M$ bound $\norm{w_n}_{L^\infty(I;\Hsp)}$. By \eqref{eq:gcont}, $g(w_n(t))\to g(w(t))$ in $\mathcal Y^*$ for a.e.\ $t\in I$. By (G2) with $v=0$, $\norm{g(w_n(t))}_{\mathcal Y^*}\le C(M)M$. So, by dominated convergence,
\[
\int_I\langle g(w_n),\varphi\rangle\,dt\to\int_I\langle g(w),\varphi\rangle\,dt
\]
for every $\varphi\in L^1(I;\mathcal Y)$. Hence $f=g(w)$, without the additional assumption. Both sides of the identity in (G5) then vanish by (G4). This is the argument of \cite[Lemma~5.3]{okazawa2012energy}.\qed
\end{proof}

\subsection{Uniqueness of weak solutions}\label{SyH}
We first treat radial solutions. By Lemma~\ref{lemz3}, they correspond to the weak solutions of the reduced equation \eqref{eq:y7}. So we work in the reduced frame. In this subsection, $c$, $r_1$, $\gamma_1$, $\gamma_2$, $P_1$, $P_2$ are exponents given by Proposition~\ref{propz4}. We let $(\mathsf q_1,r_1)$ and $(\tilde{\mathsf q},\tilde r)$ be the $D$-admissible pairs with second entries $r_1$ and $\tilde r:=c'$. Both second entries lie in $[2,r_{\max})$ because $\frac1c\in[\frac12,\frac{D+2}{2D})$. We set
\begin{equation}\label{eq:y33}
\eta := 1 - \frac{1}{\tilde{\mathsf q}} - \frac{1}{\mathsf q_1}
= 1 - \frac{D}{2}\Big(\frac1c - \frac12\Big) - \frac{D}{2}\Big(\frac12 - \frac{1}{r_1}\Big)
= 1 - \frac{D\chi}{2} > 0,
\end{equation}
where the two identities come from \eqref{eq:y8} and the positivity from \eqref{eq:y170}. For $T>0$ we use the space
\begin{equation*}
Z_T := L^{\mathsf q_1}\big((0,T); L^{r_1}(d\mu)\big) \cap L^\infty\big((0,T); L^2(d\mu)\big),
\end{equation*}
with the sum of the two norms. This norm involves no derivatives.

Weak solutions of \eqref{eq:y7} (Definition~\ref{def:weak}) are those of~\cite[Section~3.1]{cazenave2003semilinear}, with $H^1_0(\Omega)$ and $H^{-1}(\Omega)$ replaced by $H^1_{\mathcal L}$ and $(H^1_{\mathcal L})^*$. They are continuous from $I$ to $L^2(d\mu)$ \cite[Remark~3.1.2]{cazenave2003semilinear}, so the condition $u(0)=\varphi$ makes sense. By Lemma~\ref{lemz9}, $\tilde g$ is continuous, and bounded on bounded sets, from $H^1_{\mathcal L}$ to $L^c(d\mu)\subset(H^1_{\mathcal L})^*$. So $t\mapsto\tilde g(u(t))$ is strongly measurable with values in $L^c(d\mu)$, and the integral below is well defined. The proof of~\cite[Proposition~3.1.3]{cazenave2003semilinear} uses only the abstract results of Section~1.6 there. Hence, by that proposition, a function $u\in L^\infty(I;H^1_{\mathcal L})$ is a weak solution if and only if
\begin{equation}\label{eq:y41}
u(t)=e^{-it\mathcal{L}}\varphi+i\int_0^t e^{-i(t-\tau)\mathcal{L}}\,\tilde g(u(\tau))\dtau\qquad\text{for a.e. }t\in I .
\end{equation}

\begin{prop}\label{propz9}
Assume \eqref{eq:hypLWP}. Let $I\ni0$ be a bounded interval, and let $u_1$ and $u_2$ be weak solutions of \eqref{eq:y7} on $I$ with $u_1(0)=u_2(0)$. Then $u_1=u_2$ on $I$.
\end{prop}
\begin{proof}It suffices to treat $I=[0,T]$. Indeed, if $u$ is a weak solution of \eqref{eq:y7} on $[-T,0]$, then $t\mapsto\overline{u(-t)}$ is a weak solution of \eqref{eq:y7} on $[0,T]$, because $\mathcal L$ commutes with complex conjugation and $\tilde g(\bar z)=\overline{\tilde g(z)}$. We set
\begin{align*}
M:=\max\big\{\norm{u_1}_{L^\infty(I;H^1_{\mathcal L})},\norm{u_2}_{L^\infty(I;H^1_{\mathcal L})}\big\}<\infty,\qquad w:=u_1-u_2 .
\end{align*}

We first check that $w$ has a finite norm in $Z_{T'}$, so that no derivative of $w$ has to be controlled. By Lemma~\ref{lemz9}, $\tilde g(u_1)$ and $\tilde g(u_2)$ belong to $L^\infty((0,T);L^c(d\mu))$, so Proposition~\ref{propz2}\textit{(ii)} applies to their difference. Since $H^1_{\mathcal L}\hookrightarrow L^{r_1}(d\mu)$ by Corollary~\ref{corz5}, we have
\[
w\in L^\infty((0,T);L^{r_1}(d\mu))\subset L^{\mathsf q_1}((0,T);L^{r_1}(d\mu)),
\]
and also $w\in L^\infty((0,T);L^2(d\mu))$. Thus $\norm w_{Z_{T'}}<\infty$ for $0<T'\le T$.

Next, subtracting the Duhamel formulas \eqref{eq:y41} for $u_1$ and $u_2$ gives, for a.e.\ $t\in I$,
\begin{align*}
w(t)=i\int_0^te^{-i(t-\tau)\mathcal{L}}\big(\tilde g(u_1(\tau))-\tilde g(u_2(\tau))\big)\dtau .
\end{align*}
The integral is defined in $(H^1_{\mathcal L})^*$, and it coincides with $\Phi_F$ of Proposition~\ref{propz2} for
\[
F:=\tilde g(u_1)-\tilde g(u_2)\in L^\infty((0,T);L^c(d\mu)).
\]
This is clear when $F$ is a finite sum of step functions with values in $L^2(d\mu)\cap L^c(d\mu)$, and both sides depend continuously on $F$ in $L^{\tilde{\mathsf q}'}((0,T);L^c(d\mu))$, by Proposition~\ref{propz2}\textit{(ii)} and the embedding $L^c(d\mu)\hookrightarrow(H^1_{\mathcal L})^*$.

Let $0<T'\le T$. Now, using Proposition~\ref{propz2}\textit{(ii)} with the pairs $(\mathsf q_1,r_1)$ and $(\infty,2)$ on the left and $(\tilde{\mathsf q},\tilde r)$ on the right. Then by Lemma~\ref{lemz9} at a.e.\ fixed time, and applying H\"older's inequality in time, with $\frac1{\tilde{\mathsf q}'}=\frac1{\mathsf q_1}+\eta$ by \eqref{eq:y33}. This gives
\begin{equation}\label{eq:y51}
\begin{split}
\norm w_{Z_{T'}}&\le C\norm{\tilde g(u_1)-\tilde g(u_2)}_{L^{\tilde{\mathsf q}'}((0,T');L^{c}(d\mu))}
\le C M^{q-2}\Big\|\norm{w(t)}_{L^{r_1}(d\mu)}\Big\|_{L^{\tilde{\mathsf q}'}(0,T')}\\
&\le C_3\,T'^{\,\eta}M^{q-2}\,\norm w_{Z_{T'}} .
\end{split}
\end{equation}
We choose $T'\in(0,T]$ with $C_3T'^{\,\eta}M^{q-2}\le\frac12$. Since $\norm w_{Z_{T'}}<\infty$, \eqref{eq:y51} gives $\norm w_{Z_{T'}}=0$, so $u_1=u_2$ on $[0,T']$. As $u_1$ and $u_2$ are continuous with values in $L^2(d\mu)$, we have $u_1(T')=u_2(T')$, and $u_1(\cdot+T')$, $u_2(\cdot+T')$ are weak solutions with the same initial value. Since $T'$ depends only on $M$, finitely many repetitions cover $[0,T]$.\qed
\end{proof}
By Lemma~\ref{lemz3}, and because \eqref{e1} is invariant under translations in time, Proposition~\ref{propz9} shows that weak solutions of \eqref{e1} in $\Hsp_r$ are unique.

For solutions without symmetry we use polar coordinates. Write $x=r\omega$ with $\omega\in\mathbb S^{N-1}$, and $\rho=\frac{r^{a+1}}{a+1}$ as in Section~\ref{Sy1}. Let $\mathcal K$ be the metric cone $(0,\infty)\times\mathbb S^{N-1}$ with the metric $d\rho^2+\rho^2h$, where $h:=(a+1)^2g_{\mathbb S^{N-1}}$. Let $\Delta_g\ge0$ and $\Delta_h\ge0$ be the Laplacians of $\mathcal K$ and of $(\mathbb S^{N-1},h)$. Set
\begin{align*}
(Tu)(\rho,\omega):=\kappa_0\,\rho^{\frac{D-N}{2}}u(r\omega),\qquad c_0:=\frac{(N-2)^2-(D-2)^2}{4},\qquad \tilde s:=s_q-\frac{(q-2)(N-D)}{2},
\end{align*}
with $\kappa_0>0$ such that $T$ is unitary from $L^2(\R^N)$ onto $L^2(\mathcal K)$. Note that $c_0>0$.
\begin{lemma}\label{lemz27}
Assume \eqref{eq:hypLWP}.
\begin{itemize}
\item[(i)] For $u\in C_c^\infty(\R^N\setminus\{0\})$,
\begin{align*}
\Da u^2=\int_{\mathcal K}\Big(|\nabla_gTu|^2-\frac{c_0}{\rho^2}|Tu|^2\Big)\,d\mathrm{vol}_g .
\end{align*}
Consequently, let $S$ be the operator of the proof of Proposition~\ref{propz8} for $\mathcal Y=\Hsp$. Then $TST^{-1}$ is the Friedrichs extension $\mathcal L_V$ of $\Delta_g-c_0\rho^{-2}$ on $C_c^\infty(\mathcal K)$. It is also the form sum of $\Delta_g$ and $-c_0\rho^{-2}$, and $T$ maps $\Hsp$ onto its form domain.
\item[(ii)] For all $N$-admissible pairs $(\mathsf q,\mathsf r)$ and $(\tilde{\mathsf q},\tilde{\mathsf r})$ with $\mathsf r,\tilde{\mathsf r}<\frac{2N}{N-2}$, the estimates \textit{(i)} and \textit{(ii)} of Proposition~\ref{propz2} hold for $e^{-it\mathcal L_V}$ and the spaces $L^p(\mathcal K)$, with $D$ replaced by $N$.
\item[(iii)] For $2\le p<\infty$ there is $C_p>0$ such that
\[
\norm{Tu}_{L^p(\mathcal K)}=C_p\big\||x|^{-aN(\frac12-\frac1p)}u\big\|_p,
\]
and $\norm{Tu}_{L^P(\mathcal K)}\le C\norm u_{\Hsp}$ for $u\in\Hsp$ and $2\le P\le\frac{2N}{N-2}$.
\item[(iv)]
\(
T\big(|x|^{-bq}|u|^{q-2}u\big)=C\rho^{-\tilde s}|Tu|^{q-2}Tu
\)
for some $C>0$, where $\tilde s>0$ and
\begin{equation}\label{eq:stilde}
\tilde s+\frac{(q-2)(N-2)}{2}=s_q+\frac{(q-2)(D-2)}{2}<2 .
\end{equation}
\end{itemize}
\end{lemma}
\begin{proof}\textit{(i)} The identity follows from the computation of Section~\ref{Sy1} for the radial part, together with the substitution $u=\rho^{\frac{N-D}2}\tilde u$. The map $T$ sends $C_c^\infty(\R^N\setminus\{0\})$ onto $C_c^\infty(\mathcal K)$, and $C_c^\infty(\R^N\setminus\{0\})$ is dense in $\Hsp$. So $S$ is the Friedrichs extension of $-L_a$ on $C_c^\infty(\R^N\setminus\{0\})$, and the first two assertions of \textit{(i)} follow. For the form sum, we use Hardy's inequality on the cone,
\begin{align*}
\int_{\mathcal K}\frac{|\varphi|^2}{\rho^2}\,d\mathrm{vol}_g\le\frac{4}{(N-2)^2}\int_{\mathcal K}|\nabla_g\varphi|^2\,d\mathrm{vol}_g,\qquad\varphi\in C_c^\infty(\mathcal K).
\end{align*}
Since $c_0<\frac{(N-2)^2}{4}$, it shows that the form of $\mathcal L_V$ is bounded below by a positive multiple of the form of $\Delta_g$. So $\mathcal L_V$ is also the form sum of $\Delta_g$ and $-c_0\rho^{-2}$.

\noi\textit{(ii)} We use the dispersive estimate of Jia and Zhang~\cite{jia2026pointwise}. We state it directly for our cone, whose dimension is $N$ and whose cross-section is $\mathbb S^{N-1}$ with the metric $h$, that is, the sphere of radius $a+1$. The proof has three steps.

\noi\textbf{Step 1: the dispersive estimate.} Let $H=\Delta_g-c_0\rho^{-2}$, defined as in~\cite{jia2026pointwise}, and let $\nu_0^2$ be the smallest eigenvalue of $P:=\Delta_h-c_0+\frac{(N-2)^2}{4}$ on $L^2(\mathbb S^{N-1})$. We check the hypotheses of \cite[Theorem~1.6]{jia2026pointwise}. The cross-section is the sphere of radius $a+1>1$, so its conjugate radius is $\pi(a+1)>\pi$, see \cite[Remark~1.2]{jia2026pointwise}. The potential on the cross-section is the constant $-c_0$. The smallest eigenvalue of $P$ is $\frac{(D-2)^2}{4}>0$, and it is attained by the constants. So $P$ is strictly positive, $\nu_0=\frac{D-2}{2}$, and
\begin{align*}
\alpha:=\nu_0-\frac{N-2}{2}=-\frac{N-D}{2}\in\Big(-\frac{N-2}{2},0\Big).
\end{align*}
Hence \cite[Theorem~1.6]{jia2026pointwise} gives, for $t\ne0$,
\begin{align*}
\norm{e^{itH}}_{L^{p'}\to L^p}\le C|t|^{-N(\frac12-\frac1p)},\qquad 2\le p<-\frac N\alpha=\frac{2N}{N-D}.
\end{align*}
We have $\frac{2N}{N-D}>\frac{2N}{N-2}$ because $D>2$. So, once we know that $H=\mathcal L_V$ (Step~3),
\begin{equation}\label{eq:JZdisp}
\norm{e^{-it\mathcal L_V}f}_{L^p(\mathcal K)}\le C|t|^{-N(\frac12-\frac1p)}\norm f_{L^{p'}(\mathcal K)},\qquad 2\le p\le\frac{2N}{N-2},\quad t\ne0 .
\end{equation}

\noi\textbf{Step 2: the Strichartz estimates.} The Strichartz estimates for pairs away from the endpoint follow from \eqref{eq:JZdisp} and the unitarity of $e^{-it\mathcal L_V}$, as in $\R^N$. The main step is the following. Let $(\mathsf q,\mathsf r)$ be $N$-admissible with $2<\mathsf r<\frac{2N}{N-2}$, so that $2<\mathsf q<\infty$ and
\[
N\big(\frac12-\frac1{\mathsf r}\big)=\frac2{\mathsf q}.
\]
For an interval $I$ and $F\in L^{\mathsf q'}(I;L^{\mathsf r'}(\mathcal K))$, \eqref{eq:JZdisp} gives, for $t\in I$,
\begin{align*}
\Big\|\int_{I}e^{-i(t-\tau)\mathcal L_V}F(\tau)\,d\tau\Big\|_{L^{\mathsf r}(\mathcal K)}\le C\int_{I}|t-\tau|^{-\frac2{\mathsf q}}\norm{F(\tau)}_{L^{\mathsf r'}(\mathcal K)}\,d\tau ,
\end{align*}
and the same bound holds with $\int_0^t$ in place of $\int_I$. We have
\[
0<\frac2{\mathsf q}<1\qquad\text{and}\qquad\frac1{\mathsf q'}-\frac1{\mathsf q}=1-\frac2{\mathsf q}.
\]
So the Hardy--Littlewood--Sobolev inequality in one variable bounds the $L^{\mathsf q}(I)$-norm of the right-hand side by
\(
C\norm F_{L^{\mathsf q'}(I;L^{\mathsf r'}(\mathcal K))},
\)
with $C$ independent of $I$. This is Step~1 of the proof of \cite[Theorem~2.3.3]{cazenave2003semilinear}, which is given there away from the endpoint. The other steps of that proof use only Step~1, the unitarity of the group, the identity $(e^{-it\mathcal L_V})^*=e^{it\mathcal L_V}$, H\"older's inequality and interpolation. So they apply to $e^{-it\mathcal L_V}$ and give \textit{(i)} and \textit{(ii)} of Proposition~\ref{propz2} for all pairs with
\[
\mathsf r,\tilde{\mathsf r}<\frac{2N}{N-2}.
\]
Zhang and Zheng~\cite{zhang2017global} state Strichartz estimates on general metric cones, including the endpoint. 

\noi\textbf{Step 3:} $\mathbf{\textit{H}=\mathcal L_V.}$ It remains to check that $H$ is the Friedrichs extension $\mathcal L_V$. In~\cite{jia2026pointwise}, $\Delta_g$ is the Friedrichs extension from $C_c^\infty(\mathcal K)$, and $H$ is defined by Cheeger's functional calculus \cite[(2.5)--(2.6)]{jia2026pointwise}. On the $j$-th eigenspace of $\Delta_h$, it acts through the Hankel transform of order
\begin{align*}
\nu_j=\Big(\frac{(D-2)^2}{4}+\frac{j(j+N-2)}{(a+1)^2}\Big)^{1/2}>0,
\end{align*}
whose kernel
\(
(\rho\eta)^{-\frac{N-2}{2}}J_{\nu_j}(\rho\eta)
\)
behaves like $\rho^{\nu_j-\frac{N-2}{2}}$ as $\rho\to0$.

We compare this with the Friedrichs extension on each eigenspace. For $\nu_j\ge1$, the radial operator on the eigenspace is essentially self-adjoint on $C_c^\infty(0,\infty)$, so there is nothing to check. For $0<\nu_j<1$, the solutions of the radial equation near $0$ are
\(
\rho^{-\frac{N-2}{2}\pm\nu_j}.
\)
The substitution $u=\rho^{\nu_j-\frac{N-2}{2}}f$ turns the quadratic form into
\[
\int_0^\infty|f'|^2\rho^{2\nu_j+1}\,d\rho,
\]
so $\rho^{-\frac{N-2}{2}-\nu_j}$ has infinite energy near $0$. Then the argument in the proof of Proposition~\ref{propz2} shows that the Friedrichs extension is the realization with the principal solution $\rho^{\nu_j-\frac{N-2}{2}}$, see~\cite{kalf1978characterization}, and this is the realization of~\cite{jia2026pointwise}. Finally, $\mathcal L_V$ commutes with the projections onto the eigenspaces of $\Delta_h$, so its Friedrichs extension is the direct sum of these extensions.

\noi\textit{(iii)} The identity follows from $dx=C\rho^{D-N}d\mathrm{vol}_g$. For $P=\frac{2N}{N-2}$ the weight is $|x|^{-aP}$. So the bound is the inequality $\norm{|x|^{-a}u}_{\frac{2N}{N-2}}\le C\Da u$ of~\cite{caffarelli1984first}. The other values of $P$ follow by interpolation with $L^2(\mathcal K)$.

\noi\textit{(iv)} The formula for $T$ follows from the definitions. We have $\tilde s>0$ if and only if $2bq>aN(q-2)$, which holds because $b>a$ and $q<\frac{2N}{N-2}$. The identity in \eqref{eq:stilde} is immediate, and the inequality is \eqref{eq:y160}.\qed
\end{proof}

\begin{prop}\label{propz12}
Assume \eqref{eq:hypLWP}. Then weak solutions of \eqref{e1} in $\Hsp$ are unique.
\end{prop}
\begin{proof}Let $u_1$ and $u_2$ be weak solutions of \eqref{e1} in $\Hsp$ on a bounded interval $I$ that coincide at one time. By a translation in time, we may assume that this time is $0$. By Lemma~\ref{lemz27}, $Tu_1$ and $Tu_2$ belong to $L^\infty(I;T\Hsp)\cap W^{1,\infty}(I;(T\Hsp)^*)$ and solve
\begin{align*}
i\partial_t\tilde u=\mathcal L_V\tilde u-C\beta\rho^{-\tilde s}|\tilde u|^{q-2}\tilde u\qquad\text{in }(T\Hsp)^*,
\end{align*}
where $T\Hsp$ is the form domain of $\mathcal L_V$. The proof of Proposition~\ref{propz9} applies to them, with the replacements
\begin{align*}
(D,s_q,d\mu,H^1_{\mathcal L},\mathcal L)\ \longrightarrow\ (N,\tilde s,d\mathrm{vol}_g,T\Hsp,\mathcal L_V),\qquad (\Omega_1,\Omega_2)\ \longrightarrow\ \big(\{\rho<1\},\{\rho>1\}\big).
\end{align*}
Proposition~\ref{propz2} and Corollary~\ref{corz5} are replaced by Lemma~\ref{lemz27}\textit{(ii)} and \textit{(iii)}. The pairs used there have second entries in $[2,\frac{2N}{N-2})$, as in the radial case, so Lemma~\ref{lemz27}\textit{(ii)} applies. The exponents $c$, $r_1$, $\gamma_i$, $P_i$ are those of Proposition~\ref{propz4} for the pair $(N,\tilde s)$. They exist, because the proof of Proposition~\ref{propz4} uses only $D>2$, $s>0$ and \eqref{eq:y160}, and here these conditions are $N>2$, $\tilde s>0$ and \eqref{eq:stilde}. With these exponents, \eqref{eq:y140} holds up to constants, and the proof of Lemma~\ref{lemz9} is unchanged. Finally, the Duhamel formula \eqref{eq:y41} follows from \cite[Proposition~3.1.3]{cazenave2003semilinear} as before, because $L^c(\mathcal K)\hookrightarrow(T\Hsp)^*$ by Lemma~\ref{lemz27}\textit{(iii)}.
Hence $Tu_1=Tu_2$ on $I$.\qed
\end{proof}

\subsection{Well-posedness}
\begin{prop}\label{propz13}
Assume \eqref{eq:hypLWP}. For every $u_0\in\Hsp$ there are a maximal interval $I_{\max}=(-T_{\min},T_{\max})\ni0$ and a unique weak solution $u$ of \eqref{e1} on $I_{\max}$ with $u(0)=u_0$. Moreover:
\begin{itemize}
\item[(i)] $u\in C(I_{\max};\Hsp)\cap C^1(I_{\max};\Hsp^*)$, and $\norm{u(t)}_2=\norm{u_0}_2$, $\mathcal E(u(t))=\mathcal E(u_0)$ for every $t\in I_{\max}$;
\item[(ii)] if $T_{\max}<\infty$, then $\norm{u(t)}_{\Hsp}\to\infty$ as $t\uparrow T_{\max}$, and similarly for $T_{\min}$;
\item[(iii)] if $u_0^n\to u_0$ in $\Hsp$ and $[t_1,t_2]\subset I_{\max}$, then the solutions $u^n$ with $u^n(0)=u_0^n$ are defined on $[t_1,t_2]$ for $n$ large, and $u^n\to u$ in $C([t_1,t_2];\Hsp)$;
\item[(iv)] if $u_0$ is radial, then $u(t)$ is radial for every $t\in I_{\max}$.
\end{itemize}
\end{prop}
\begin{proof}\textit{(i)} Weak solutions in $\Hsp$ are unique by Proposition~\ref{propz12}. Since \eqref{e1} is autonomous, Proposition~\ref{propz8} therefore gives the following. For every $t_0\in\R$ and $w\in\Hsp$ with $\norm w_{\Hsp}\le M$, there is a solution on $[t_0-T_M,t_0+T_M]$ with the value $w$ at $t_0$, which is continuous in $\Hsp$ and conserves the mass and the energy.

Let $I_{\max}$ be the union of all open intervals $I\ni0$ on which \eqref{e1} has a weak solution with the value $u_0$ at $0$. By uniqueness, these solutions agree where their intervals overlap. So they define one solution $u$ on $I_{\max}$, and \textit{(i)} holds.

\noi\textit{(ii)} Assume that $T_{\max}<\infty$ and that $\norm{u(t_n)}_{\Hsp}\le M$ for some sequence $t_n\uparrow T_{\max}$. Then the solution with the value $u(t_n)$ at $t_n$ extends $u$ to $(-T_{\min},t_n+T_M)$. For $n$ large, $t_n+T_M>T_{\max}$, which contradicts the maximality of $I_{\max}$. The argument for $T_{\min}$ is the same.

\noi \textit{(iii)} We may assume $t_1\le0\le t_2$. Set
\[
M:=1+2\sup_{t\in[t_1,t_2]}\norm{u(t)}_{\Hsp},\qquad I_M:=[-T_M,T_M].
\]
For $n$ large, $\norm{u_0^n}_{\Hsp}\le M$. So $u^n$ is defined on $I_M$, and $\norm{u^n(t)}_{\Hsp}\le2M$ there by Proposition~\ref{propz8}. By the equation and the bound (G2) in the proof of Proposition~\ref{propz8}, it follows that
\begin{equation}\label{eq:dtbound}
\sup_{n}\ \norm{\partial_tu^n}_{L^\infty(I_M;\Hsp^*)}<\infty .
\end{equation}
By \cite[Lemma~3.6]{okazawa2012energy}, there are a subsequence and $\tilde u\in L^\infty(I_M;\Hsp)\cap W^{1,\infty}(I_M;\Hsp^*)$ such that
\[
u^n(\tau)\rightharpoonup\tilde u(\tau)\ \text{ in }\Hsp\qquad\text{for every }\tau\in I_M .
\]
By \eqref{eq:gcont}, $g(u^n(\tau))\to g(\tilde u(\tau))$ in $\Hsp^*$ for every $\tau$. So we can pass to the limit in the equation integrated in time, and $\tilde u$ is a weak solution with $\tilde u(0)=u_0$. Hence $\tilde u=u$ on $I_M$ by uniqueness. As the limit does not depend on the subsequence, the whole sequence converges.

Now let $t_n\to t$ in $I_M$. By \eqref{eq:dtbound}, $u^n(t_n)-u^n(t)\to0$ in $\Hsp^*$, so $u^n(t_n)\rightharpoonup u(t)$ in $\Hsp$. By the conservation laws for $u^n$ and $u$,
\begin{align*}
\norm{u^n(t_n)}_2&=\norm{u^n_0}_2\to\norm{u_0}_2=\norm{u(t)}_2,\\
\mathcal E(u^n(t_n))&=\mathcal E(u^n_0)\to\mathcal E(u_0)=\mathcal E(u(t)),
\end{align*}
and $J(u^n(t_n))\to J(u(t))$ by Lemma~\ref{lemz12}. Hence $\Da{u^n(t_n)}\to\Da{u(t)}$. Together with the weak convergence, this gives $u^n(t_n)\to u(t)$ in $\Hsp$. As $u$ is continuous and $(t_n)$ is arbitrary, $u^n\to u$ in $C(I_M;\Hsp)$.

To reach $[t_1,t_2]$, we repeat the argument from the times $kT_M\in[t_1,t_2]$, $k\in\mathbb Z$. At these times $u^n(kT_M)\to u(kT_M)$ in $\Hsp$, so $\norm{u^n(kT_M)}_{\Hsp}\le M$ for $n$ large. This proves \textit{(iii)}.

\noi\textit{(iv)} Let $R$ be a rotation of $\R^N$. Then $u(t,R\,\cdot)$ is a weak solution with the same initial value, so it equals $u$ by uniqueness.\qed
\end{proof}

\noi\textbf{Proof of Theorem~\ref{thm:main}\textit{(ii)}.} Assume \eqref{eq:hyp}, let $u_0\in\Hsp$, and let $u$ be the solution of Proposition~\ref{propz13}. By the conservation laws and Lemma~\ref{lemz10}\textit{(ii)}, $\norm{u(t)}_{\Hsp}$ is bounded on $I_{\max}$. So $I_{\max}=\R$ by Proposition~\ref{propz13}\textit{(ii)}. The other assertions are those of Proposition~\ref{propz13}.\qed

\begin{rem}[The range $q\ge\qflat$]\label{remz2}
For $\qflat\le q<2^\sharp$, solutions with small data in $\mathcal H$ are global by Theorem~\ref{thm:wide}\textit{(iii)} and \textit{(iv)}. We do not know whether the threshold $\norm Q_2$ in Theorem~\ref{thm:wide}\textit{(iii)} is sharp. In other words, we do not know whether some solution with $\norm{u_0}_2\ge\norm Q_2$ blows up. A formal virial computation as in \cite[Proposition~4.1]{farah2016global} with the weight $|x|^{2+2a}$ suggests that negative-energy data with $|x|^{1+a}u_0\in L^2(\R^N)$ blow up in finite time. We do not prove this.

Zheng and Zhu~\cite{zheng2024strong} proved strong instability of standing waves of \eqref{e1} with large frequency for $\qflat\le q<2^\sharp$, $q<6$ and $bq\le2+2a$. They assume that \eqref{e1} is locally well posed in the energy space. Their results concern radial solutions \cite[Lemmas~2.8 and~3.2]{zheng2024strong}. For $a<b<a+1$, which is not a hypothesis of~\cite{zheng2024strong}, Proposition~\ref{propz13} gives this local well-posedness. Their proof also uses the localized virial identity \cite[Lemma~2.6]{zheng2024strong}. We do not justify this identity for solutions in $C(I;\mathcal H)$.
\end{rem}

\subsection{Orbital stability}\label{Sy7}

In this subsection, we prove Theorem~\ref{thm:main}\textit{(iii)} by the Cazenave--Lions argument~\cite{cazenave1982orbital}, with orbital stability in the sense of Definition~\ref{d10}.

\noi\textbf{Proof of Theorem~\ref{thm:main}\textit{(iii)}.}
Suppose the conclusion fails. Then there exist $\ep_0>0$, a sequence
$(u_{0,n})\subset\Hsp$ and times $t_n$ such that
\begin{equation}\label{eq:y55}
\inf_{v\in\mathcal M_\vr}\norm{u_{0,n}-v}_{\Hsp}\ra0
\end{equation}
and, denoting by $u_n$ the global solution with datum $u_{0,n}$ given by
Theorem~\ref{thm:main}\textit{(ii)},
\begin{equation}\label{eq:y56}
\inf_{v\in\mathcal M_\vr}\norm{u_n(t_n)-v}_{\Hsp}\ge\ep_0
\qquad\text{for every }n .
\end{equation}

By \eqref{eq:y55}, there are $v_n\in\mathcal M_\vr$ with $\norm{u_{0,n}-v_n}_{\Hsp}\ra0$. The set $\mathcal M_\vr$ is bounded in $\Hsp$. The $L^2$-norm and $\mathcal E$ are Lipschitz on bounded subsets of $\Hsp$, for $\mathcal E$ by \eqref{c1} as in the proof of Lemma~\ref{lemz11}. So $\norm{u_{0,n}}_2\ra\vr$ and $\mathcal E(u_{0,n})\ra m(\vr)$. Set $w_n:=u_n(t_n)$. By the conservation laws of Theorem~\ref{thm:main}\textit{(ii)}, $\norm{w_n}_2\ra\vr$ and $\mathcal E(w_n)\ra m(\vr)$. So $(w_n)$ is bounded in $\Hsp$ by Lemma~\ref{lemz10}\textit{(ii)}.

Let $\theta_n:=\vr/\norm{w_n}_2$ and $\hat w_n:=\theta_nw_n\in S_\vr$. Then $\theta_n\ra1$ and
\[
\norm{\hat w_n-w_n}_{\Hsp}=\abs{\theta_n-1}\norm{w_n}_{\Hsp}\ra0.
\]
By \eqref{eq:y13},
\begin{align*}
\abs{\mathcal E(\hat w_n)-\mathcal E(w_n)}
\le\frac{\abs{\theta_n^2-1}}{2}\, {\Da{w_n}^2}
+\frac{\beta\abs{\theta_n^{q}-1}}{q}\big\|\abs x^{-b}w_n\big\|^q_q\ra0,
\end{align*}
because both norms are bounded, the second by \eqref{c1}. So $(\hat w_n)$ is a minimizing sequence. By Theorem~\ref{thm:main}\textit{(i)}, a subsequence converges in $\Hsp$ to some $v\in\mathcal M_\vr$. Here the compactness of \emph{every} minimizing sequence is essential, since $(\hat w_n)$ is determined by the data and the times $t_n$, and nothing else is known about it. Hence $w_n\ra v$ along this subsequence. Then
\[
\inf_{z\in\mathcal M_\vr}\norm{w_n-z}_{\Hsp}\le\norm{w_n-v}_{\Hsp}\ra0,
\]
which contradicts \eqref{eq:y56}.\qed

By Theorem~\ref{thm:unique}, $\mathcal M_\vr=\{e^{i\theta}Q_\vr:\theta\in\R\}$. So this single orbit is orbitally stable.

\section{\texorpdfstring{The range $2<q<2^\sharp$}{The range 2<q<2\#}}\label{Sy8}

In this section, we assume \eqref{eq:hypLWP} and prove Theorem~\ref{thm:wide}. We set
\begin{align*}
W(v):=\frac{J(v)}{\Da v^{\delta_q q}\norm v_2^{(1-\delta_q)q}} .
\end{align*}
By the definition of $\C$, we have $\C=\sup_{\Hsp\setminus\{0\}}W$. A direct computation, as for \eqref{eq:y14}, shows that $W(\mu v(t\,\cdot))=W(v)$ for all $\mu,t>0$.
\begin{lemma}\label{lemz30}
There is $v\in\Hsp_r$ with $v\ge0$, $\norm v_2=\Da v=1$ and $W(v)=\C $. Every such $v$ is a weak solution of
\begin{equation}\label{eqW}
-L_av+\frac{1-\delta_q}{\delta_q}\,v=\frac{1}{\delta_q \C }\,|x|^{-bq}v^{q-1}\qquad\text{in }\Hsp^* .
\end{equation}
\end{lemma}
\begin{proof}By Lemma~\ref{lemz15}, $W(v^\sharp)\ge W(v)$ for every $v\ne0$, so there is a maximizing sequence $(v_n)\subset\Hsp_r$ with $v_n\ge0$, and by the invariance of $W$ we may assume $\norm{v_n}_2=\Da{v_n}=1$. Then $J(v_n)=W(v_n)\to \C $. Up to a subsequence, $v_n\rightharpoonup v$ in $\Hsp_r$, and $J(v)=\C >0$ by Lemma~\ref{lemz12}. Hence $v\ne0$, $v\ge0$, $\norm v_2\le1$ and $\Da v\le1$, so $$\C \ge W(v)\ge J(v)=\C .$$ Thus $W(v)=\C $ and $\norm v_2=\Da v=1$. Since $v$ maximizes $W$ on $\Hsp\setminus\{0\}$, the derivative of $\varepsilon\mapsto\log W(v+\varepsilon\varphi)$ vanishes at $\varepsilon=0$ for every $\varphi\in\Hsp$. By Lemma~\ref{lemz11} and $\norm v_2=\Da v=1$, $J(v)=\C $, this is \eqref{eqW}.\qed
\end{proof}

\noi\textbf{Proof of Theorem~\ref{thm:wide}.} Let $v$ be given by Lemma~\ref{lemz30}, and set $\tilde Q(x):=\kappa_1v(tx)$, with
\begin{align*}
t^{2+2a}=\frac{\delta_q}{1-\delta_q},\qquad \kappa_1^{q-2}=\frac{t^{2+2a-bq}}{\beta\delta_q \C }.
\end{align*}
As in the proof of Lemma~\ref{lemz22}, \eqref{eqW} becomes \eqref{main2} with $\la=1$, so $\tilde Q$ solves \eqref{eq:y21} with $\la=1$. By Proposition~\ref{propz7}\textit{(i)}, it is the only solution, and we call it $Q$. For $q<\qflat$ it is the function of Theorem~\ref{thm:unique}, again by Proposition~\ref{propz7}\textit{(i)}. By Lemma~\ref{lemz22} and Proposition~\ref{propz7}\textit{(i)}, $Q_\la$ is the only solution of \eqref{eq:y21} for every $\la>0$. It is positive by Step~3 of the proof of Proposition~\ref{propz7}, and nondegenerate by Proposition~\ref{propz7}\textit{(ii)}. This proves \textit{(i)}.

By the invariance of $W$, $W(Q)=W(v)=\C $, so equality holds in \eqref{c1} for $Q$. From $\norm v_2=\Da v=1$ and $J(v)=\C $ we get
\begin{equation}\label{eqQid}
\Da Q^2=t^{2+2a}\norm Q_2^2=\frac{\delta_q}{1-\delta_q}\norm Q_2^2,\qquad \beta J(Q)=\beta\kappa_1^{q-2}t^{bq}\C \norm Q_2^2=\frac{\norm Q_2^2}{1-\delta_q},
\end{equation}
and inserting \eqref{eqQid} into $\C =W(Q)$ gives the formula in \textit{(ii)}. Now let $v\in\Hsp\setminus\{0\}$ with $W(v)=\C $. By Lemma~\ref{lemz15}, $\C \ge W(v^\sharp)\ge W(v)$, so $W(v^\sharp)=W(v)$, which forces $\Da{v^\sharp}=\Da{|v|}=\Da v$. Hence $|v|=v^\sharp$ by Lemma~\ref{lemz15}.

Choose $\mu_1,t_1>0$ such that $v_1:=\mu_1|v|(t_1\,\cdot)$ satisfies $\norm{v_1}_2=\Da{v_1}=1$. By Lemma~\ref{lemz30}, $v_1$ solves \eqref{eqW}, so $\kappa_1v_1(t\,\cdot)=Q$ by the first part of the proof. In particular, $|v|$ is continuous and positive on $\R^N\setminus\{0\}$. Step~3 of the proof of Lemma~\ref{lemz17} uses only this and $\Da{|v|}=\Da v$, and it gives $v=e^{i\theta}|v|$ for some $\theta\in\R$. The converse follows from the invariance of $W$.

For \textit{(iii)} and \textit{(iv)}, let $u_0\in\Hsp$, let $u\in C(I_{\max};\Hsp)$ be the maximal solution with $u(0)=u_0$ (Proposition~\ref{propz13}), and set $m:=\norm{u_0}_2$ and $y(t):=\Da{u(t)}$, which is continuous. By \eqref{c1} and the conservation laws,
\begin{equation}\label{eqF}
\mathcal E(u_0)\ge F(y(t)),\qquad F(y):=\frac12y^2-\frac{\beta \C }{q}\,m^{(1-\delta_q)q}y^{\delta_q q}.
\end{equation}
If $q=\qflat$, then $\delta_q q=2$, and \textit{(ii)} gives $\frac{2\beta \C }{\qflat}=\norm Q_2^{2-\qflat}$, so
\[
F(y)=\frac12\big(1-(m/\norm Q_2)^{\qflat-2}\big)y^2.
\]
If $m<\norm Q_2$, then $y$ is bounded on $I_{\max}$, and $u$ is global by the blow-up alternative (Proposition~\ref{propz13}\textit{(ii)}). This proves \textit{(iii)}.

If $\qflat<q<2^\sharp$, then $\delta_q q>2$. The function $F$ increases on $[0,y_*]$ and decreases on $[y_*,\infty)$, where
\[
\beta\delta_q \C m^{(1-\delta_q)q}y_*^{\delta_q q-2}=1,
\]
and
\[
F(y_*)=\big(\frac12-\frac1{\delta_q q}\big)y_*^2.
\]
For $m=\norm Q_2$, \eqref{eqQid} gives $y_*=\Da Q$ and $F(y_*)=\mathcal E(Q)$. Since $y_*$ is proportional to $m^{-\kappa}$,
\begin{align*}
y_*\,m^{\kappa}=\Da Q\norm Q_2^{\kappa},\qquad F(y_*)\,m^{2\kappa}=\mathcal E(Q)\norm Q_2^{2\kappa}.
\end{align*}
So the assumptions of \textit{(iv)} say that $\mathcal E(u_0)<F(y_*)$ and $y(0)<y_*$. By \eqref{eqF}, $F(y(t))<F(y_*)$, so $y(t)\ne y_*$ for every $t\in I_{\max}$, and by continuity $y(t)<y_*$ on $I_{\max}$. Hence $u$ is global by the blow-up alternative, and $y(t)\,m^\kappa<\Da Q\norm Q_2^\kappa$ for every $t$.\qed

\begin{rem}[The case $q=\qflat$]\label{remz5}
Let $q=\qflat$, so that $\delta_q q=2$ and $\mathcal E(v_t)=t^{2+2a}\mathcal E(v)$ by \eqref{eq:y14}. By Theorem~\ref{thm:wide}\textit{(ii)}, $\frac{2\beta \C }{\qflat}=\norm Q_2^{2-\qflat}$, and \eqref{c1} gives
\begin{align*}
\mathcal E(v)\ge\frac12\Big(1-\big(\vr/\norm Q_2\big)^{\qflat-2}\Big)\Da v^2\qquad\text{for }v\in S_\vr .
\end{align*}
So $m(\vr)\ge0$ for $\vr\le\norm Q_2$, and then $m(\vr)=0$, because $\mathcal E(v_t)\to0$ as $t\to0$. On the other hand, \eqref{eqQid} gives $\mathcal E(Q)=0$ and
\[
\mathcal E(\mu Q)=\frac12\big(\mu^2-\mu^{\qflat}\big)\Da Q^2<0
\]
for $\mu>1$. For $\vr>\norm Q_2$ and $v:=\frac{\vr}{\norm Q_2}Q\in S_\vr$ we get $\mathcal E(v_t)=t^{2+2a}\mathcal E(v)\to-\infty$ as $t\to\infty$, so $m(\vr)=-\infty$.
\end{rem}
	\medskip
	      	  \noindent \textbf{Funding} \\
              The second author gratefully acknowledge the financial support provided by the Anusandhan National Research Foundation (ANRF), India, under the project sanction number\\ ANRF/ARGM/2025/002376/MTR.
              
\medskip
\noindent \textbf{Competing Interests} \\
The authors declare no conflict of interest.
\bibliographystyle{siam}
\bibliography{ref}
\end{document}